\documentclass[letterpaper,11pt,reqno]{amsart}

\usepackage[margin=1.05in]{geometry}
\usepackage{amsmath,amssymb,amsthm,mathtools,mathrsfs, multicol}
\usepackage{bm,bbm}
\usepackage{enumitem}
\usepackage{microtype}
\usepackage{xcolor}
\usepackage{hyperref}
\usepackage[nameinlink,noabbrev]{cleveref}

\hypersetup{
  pdftitle={The Sharp Dynamical Maximum of the Critical Erd\H{o}s--R\'enyi Random Graph},
  pdfauthor={Shankar Bhamidi, Amarjit Budhiraja, Souvik Ray},
  colorlinks=true,
  linkcolor=blue!55!black,
  citecolor=blue!55!black,
  urlcolor=blue!55!black
}

\allowdisplaybreaks

\newcommand{\dd}{\,\mathrm{d}}

\newcommand{\fA}{\mathfrak{A}}

\newtheorem{theorem}{Theorem}[section]
\newtheorem{proposition}[theorem]{Proposition}
\newtheorem{lemma}[theorem]{Lemma}
\newtheorem{corollary}[theorem]{Corollary}

\theoremstyle{definition}
\newtheorem{definition}[theorem]{Definition}

\theoremstyle{remark}
\newtheorem{remark}[theorem]{Remark}

\AddToHook{env/theorem/begin}{\crefalias{section}{theorem}\crefalias{theorem}{theorem}}
\AddToHook{env/proposition/begin}{\crefalias{section}{proposition}\crefalias{theorem}{proposition}}
\AddToHook{env/lemma/begin}{\crefalias{section}{lemma}\crefalias{theorem}{lemma}}
\AddToHook{env/corollary/begin}{\crefalias{section}{corollary}\crefalias{theorem}{corollary}}
\AddToHook{env/claim/begin}{\crefalias{section}{claim}\crefalias{theorem}{claim}}
\AddToHook{env/definition/begin}{\crefalias{section}{definition}\crefalias{theorem}{definition}}
\AddToHook{env/assumption/begin}{\crefalias{section}{assumption}\crefalias{theorem}{assumption}}
\AddToHook{env/remark/begin}{\crefalias{section}{remark}\crefalias{theorem}{remark}}

\begin{document}

\title{The Sharp Dynamical Maximum of the Critical Erd\H{o}s--R\'enyi Random Graph}

\date{}

\author[S. Bhamidi]{Shankar Bhamidi$^{1}$}
\author[A. Budhiraja]{Amarjit Budhiraja$^{1}$}
\author[S. Ray]{Souvik Ray$^{2}$}

\thanks{$^{1}$Department of Statistics and Operations Research, University of North Carolina,
  Chapel Hill, NC 27599. Email: \texttt{bhamidi@email.unc.edu}, \texttt{budhiraj@email.unc.edu}.}
\thanks{$^{2}$Department of Mathematics, Iowa State University, Ames, IA 50011.
  Email: \texttt{souvikr@iastate.edu}.}


\begin{abstract}
We consider the stationary dynamical Erd\H{o}s--R\'enyi graph at criticality,
in which every edge is refreshed at rate one and each fixed-time marginal has
the law of the Erd\H{o}s--R\'enyi graph on $n$ vertices with edge probability $1/n$.  If $M_n$ is the largest component size observed during one
unit of time, we prove
$$ \frac{M_n}{n^{2/3}(\log n)^{1/3}}
  \stackrel{p}{\to}
  \left(\frac83\right)^{1/3},$$
resolving the sharp-constant conjecture of~\cite{RobertsSengul}.  The
constant balances the static cost $\exp(-A^3/8)$ of observing an unusually large
critical component of size at least $An^{2/3}$ against the $O(n^{1/3+o(1)})$ effective opportunities available in a
unit time interval. The upper bound uses interval-union graphs and a
near-critical static tail estimate from~\cite{RobertsStatic}, while the lower bound is obtained by coupling critical configurations from nearby times through the barely subcritical common core decomposition of~\cite{LubetzkyPeled}. A key tool is a uniform exponent-level
moderate-deviation result for the largest component size in a critical
rank-one weighted random graph.
\end{abstract}

\maketitle

\section{Introduction and main result}
\label{sec:model-results}

The Erd\H{o}s--R\'enyi random graph $\text{ER}(n,p)$ is the graph on the vertex set
$[n]:=\{1,\ldots,n\}$ in which each pair of vertices is joined independently
with probability $p$. Erd\H{o}s and R\'enyi~\cite{ErdosRenyi1959} and Gilbert~\cite{Gilbert1959} independently introduced this random graph model (although the model by~\cite{ErdosRenyi1959} was slightly different but very closely related) and subsequently its component structure was analyzed by~\cite{ErdosRenyi1960}. Since then many properties of this model have been extensively studied due to its apparent simplicity and it has been considered a very basic object to model network structures, see for example~\cite{Bollobas2001,vdHofstad2017,Newman2003,AlbertBarabasi2002} and references therein.

The
classical phase transition for the Erd\H{o}s--R\'enyi random graph occurs when $p$ is of order $1/n$.  If $p=c/n$
with $c<1$ fixed, the largest components have logarithmic size, whereas for
$c>1$ a unique component containing a positive fraction of the vertices
emerges.  At the boundary $p=1/n$, there is no giant component, but the
largest components have size of order $n^{2/3}$.  It is this intermediate scale that
makes the critical graph especially sensitive to small perturbations. Aldous~\cite{Aldous} described the critical window
$p=1/n+\lambda n^{-4/3}$ through the excursions of a Brownian motion with
parabolic drift: after rescaling by $n^{-2/3}$, the ordered component sizes
converge to the ordered excursion lengths above $0$ for the reflected (at $0$) Brownian motion with drift $(\lambda-s)$ at time $s \geq 0$. The evolution of the connected components across the critical
window is governed by the multiplicative coalescent.

The focus of this paper is a dynamical model of this critical Erd\H{o}s--R\'enyi random graph, denoted by $(G^n_t)_{0\le t\le1}$. This was introduced by~\cite{RobertsSengul} as a simple model for dynamical networks, see the discussions and references therein for more background on the literature of temporal networks. In this model, $G^n_0$ is distributed as the critical graph $\text{ER}(n,1/n)$
 and every possible edge has an independent rate-one exponential clock attached to it. Whenever a clock rings, we remove the corresponding edge
if it exists, and then place an edge with probability $1/n$, independently of everything else. Clearly, $\text{ER}(n,1/n)$ is invariant for this process, so for each $t \geq 0$, $G^n_t$
is a realization of the critical Erd\H{o}s--R\'enyi graph. This process can be viewed as a mean-field analogue of dynamical percolation introduced by~\cite{HPS97}. For any
graph $g$, let $\mathcal{C}_{\max}(g)$ be a largest connected component, and we set
\begin{equation}
  L_n(t):=|\mathcal{C}_{\max}(G^n_t)|,
  \qquad
  M_n:=\sup_{0\le t\le1}L_n(t).
  \label{eq:dynamical-model}
\end{equation}
At each deterministic time, $L_n(t)$ is of order $n^{2/3}$.  Over a full unit
of time, however, the process has repeated opportunities to realize a much
rarer and larger component.  The central question is how large the resulting
maximum $M_n$ can be.~\cite{RobertsSengul} initiated this question and proved that $M_n$ has
order $n^{2/3}(\log n)^{1/3}$ with high probability.  More precisely, they
proved the following result.
\begin{theorem}\cite[Theorem 1.1]{RobertsSengul}
\label{thm:rob-sengul}
For the process in \eqref{eq:dynamical-model}, we have
$$\mathbb{P}\left(\frac{M_n}{n^{2 / 3} (\log n)^{1 / 3}}>\beta\right) \to \begin{cases}1 & \text { if } \beta< (8/9)^{1/3}, \\ 0 & \text { if } \beta> (8/3)^{1/3} .\end{cases}$$
\end{theorem}

The analysis of~\cite{RobertsSengul} left a gap between the two bounds, along with a conjecture that the upper constant $\beta^\star:=(8/3)^{1/3}$ is the correct limit. Our main result proves this conjecture:

\begin{theorem}
\label{thm:sharp-dynamical-maximum}
For the process in \eqref{eq:dynamical-model}, the following assertions hold.
\begin{enumerate}[label=\textup{(\alph*)},leftmargin=2.2em]
\item \textbf{Upper bound :} For every fixed $\beta>\beta^\star$,
\begin{equation}
  \lim_{n \to \infty}  \mathbb P\!\left(M_n\ge \beta n^{2/3}(\log n)^{1/3}\right) = 0.
  \label{eq:sharp-upper-half}
\end{equation}
\item \textbf{Lower bound :} For every fixed $\beta\in(0,\beta^\star)$,
\begin{equation}
  \lim_{n \to \infty} \mathbb P\!\left(M_n\ge \beta n^{2/3}(\log n)^{1/3}\right) = 1.
  \label{eq:sharp-lower-half}
\end{equation}
\end{enumerate}
Consequently,
\begin{equation*}
  \frac{M_n}{n^{2/3}(\log n)^{1/3}}\stackrel{p}{\to}\beta^\star = \left(\frac83\right)^{1/3}.
\end{equation*}
\end{theorem}

\subsection{Discussions}
The scale and the constant in~\Cref{thm:sharp-dynamical-maximum} come from a balance between rarity and dynamical
opportunity.  For a fixed critical Erd\H{o}s--R\'enyi graph, the logarithmic cost of a component
of size at least \(\beta n^{2/3}(\log n)^{1/3}\) is
\((\beta^3/8)\log n\), i.e.,
$$ \log \mathbb P\bigl( |\mathcal{C}_{\max}(\text{ER}(n,1/n))|\ge \beta (\log n)^{1/3}n^{2/3}\bigr) \approx -\dfrac{\beta^3}{8}\log n. $$
The cubic exponent in this cost goes back to ~\cite{Pit01}, who obtained the asymptotic tail probabilities for the largest component in near-critical Erd\H{o}s--R\'enyi graphs having size exceeding $An^{2/3}$ as $A \to \infty$. Here, however, the multiple $\beta(\log n)^{1/3}$ grows with $n$, and the required estimate follows from the related quantitative analysis by~\cite{RobertsStatic}.
On the other hand, over any small time interval of length $\varepsilon_n$, the dynamical model resamples each edge with probability  equal to $1-\exp(-\varepsilon_n) \approx \varepsilon_n$. If $G^n$ is a critical Erd\H{o}s--R\'enyi graph of size $n$ and $G^{n,\varepsilon}$ is another critical Erd\H{o}s--R\'enyi graph obtained by resampling each edge of $G^n$ independently with probability $\varepsilon$, ~\cite{LubetzkyPeled} established the following noise sensitivity result : For any Boolean function $f_n$ of the component-size vector of graphs with  $n$ vertices, we have  $f_n(G^n)$ and $f_n(G^{n,\varepsilon_n})$ becoming asymptotically independent (resp., equal) provided $\varepsilon_n^3n \to \infty$ (resp., $\varepsilon_n^3n \to 0$). In other words, critical component sizes evolve on the time scale $n^{-1/3}$, which also appears in the process-level scaling limit for
critical dynamical percolation~\cite{Rossignol}. A unit interval, therefore,
contains, heuristically, $n^{1/3}$ effective opportunities for the largest component to have size of at least $\beta(\log n)^{1/3}n^{2/3}$.  Balancing the number of opportunities with the cost of one success gives
\(\beta^3/8=1/3\), and hence
\(\beta=\beta^\star=(8/3)^{1/3}\).

There is a complementary process-level description at the same critical time
scale.  \cite{Rossignol} proves convergence of the rescaled component process under
resampling intensity \(n^{-1/3}\) to a continuum fragmentation--coalescence
dynamics, see~\cite[Theorem~3.7]{Rossignol}, while~\cite{LubetzkyPeled} locates, as mentioned before, the
decorrelation threshold for component-size vectors at the same scale.  Those results concern typical critical
components under rescaled dynamics, whereas the focus here is on a rarer level
that grows like \((\log n)^{1/3}\) above the usual component scale, so a
process limit at fixed rescaled mass does not by itself determine this
maximum.

This paper proves the conjecture by~\cite{RobertsSengul} about the exact leading order asymptotics for $M_n$. A centered limiting law would require substantially more local information, for example identifying how
long an extreme component persists and how several extreme occurrences
cluster.  There are other interesting questions about the dynamical model not related to the leading maximum. Specifically, our analysis does not determine the size, measure, or
Hausdorff geometry of the exceptional-time set (the set of time-instants $t$ for which $L_n(t) \geq \beta n^{2/3}(\log n)^{1/3}$), nor the conditional shape of
the component seen at a typical exceptional time.  It also does not address
the minimum of the largest component process $\left\{L_n(t) : 0 \leq t \leq 1 \right\}$.  These directions were already
mentioned among the questions posed by~\cite{RobertsSengul}; each possibly requires information not supplied by our analysis here.

\subsection{Main ideas behind the proof}
We now spend the rest of this section discussing the basic ideas behind the proof of~\Cref{thm:sharp-dynamical-maximum}. For the upper bound in~\eqref{eq:sharp-upper-half}, we first partition the interval $[0,1]$ into approximately $n^{1/3+o(1)}$ equal sub-intervals, each of length $\approx n^{-1/3+o(1)}$. On each of these sub-intervals, we consider the union graph which keeps an edge if and only if it appeared at least once in the dynamical process during that time interval. This union graph will be again an Erd\H{o}s--R\'enyi graph in the critical window and we can estimate the tail probabilities for its largest component using the sharp quantitative bounds from~\cite{RobertsStatic}. We then estimate the tail probabilities of $M_n$ using a union bound over all such sub-intervals and complete the proof of~\eqref{eq:sharp-upper-half}. Although this proof is already present in~\cite{RobertsSengul}, we still reproduce it in~\Cref{sec:dynamic-upper} for the sake of completeness. We also emphasize the improved estimate on the tail probabilities of $M_n$, stated in~\Cref{prop:optimized-dynamical-upper-tail}, along with the explicit constant in~\eqref{eq:optimized-dynamical-upper} which may be useful in further applications.

The lower bound in~\eqref{eq:sharp-lower-half} cannot be obtained directly by sampling the process every $n^{-1/3}$ units of time, since even at spacing \(n^{-1/3+o(1)}\), consecutive graphs retain a large common
subgraph and therefore the samples do not have the needed independence properties. \cite{RobertsSengul} proved their sub-optimal lower bound by a second moment method and techniques from discrete Fourier analysis. We instead take the probabilistic route, using the
common-core decomposition introduced by~\cite{LubetzkyPeled} to prove their noise-sensitivity result.  Two nearby critical
configurations can be coupled by first revealing a common barely subcritical
graph and then adding separate fresh edges.  If we consider the
connected components of the common core as weighted vertices, conditional
on this core, the fresh edges between the weighted vertices form a rank-one random graph. The general idea of
reaching the critical window by connecting barely subcritical blobs also
appears in the universality framework of~{\cite[Section~3]{BBBSW25}}. To apply this common-core decomposition in our set up, we consider the dynamical process observed at time $t$ and $t+h$ for $h$ in the scale of $n^{-1/3}$, and $H^n_{t,t+h}$ being the common barely subcritical core of $G^n_t$ and $G^{n}_{t+h}$. A uniform estimate on the probability of rank-one weighted random graphs having large components provides us with a lower bound on the conditional (on $H^n_{t,t+h}$) probability of $G^n_{t+h}$ having an extreme size component, uniform on the typical configuration of the core $H^n_{t,t+h}$. It can then be converted into a uniform lower bound for the
one-step success probability (i.e., $G^n_{t+h}$ having an extreme component) from a high-probability collection of configurations for $G_t^n$.  Iterating this bound accumulates enough chances to find
an extreme component, proving the lower bound.

As mentioned before, an important tool in our analysis is a uniform moderate deviation estimate for the largest component size in rank-one weighted random graphs.  For a positive vector
$\mathbf{x}=(x_1,\ldots,x_N)$ and $q>0$, let $\mathscr{W}(\mathbf{x},q)$ be the random graph
on the vertex set $[N]$ in which the edge connecting vertex $i$ and $j$ (for distinct $i,j$) is present with probability
$1-\exp(-q x_i x_j)$, independent of other edges. We think of $x_i$ as the {size (or weight)} of vertex $i$; hence a component $\mathcal{C}$ of $\mathscr{W}(\mathbf{x},q)$ has size $w(\mathcal{C}) := \sum_{i \in \mathcal{C}} x_i$. Write
\begin{equation*}
  \sigma_r=\sum_{i=1}^N x_i^r,
  \qquad
  x_{\max}=\max_{1\le i\le N}x_i.
\end{equation*}
\cite{Aldous} proved that the component spectrum of this weighted random graph can be approximated by excursion lengths above zero of reflected Brownian motion with drift $t-s$ at time $s$, under the  assumptions that $\sigma_3/\sigma_2^3 \approx 1, q-\sigma_2^{-1}\approx t$ and $x_{\max}/\sigma_2 \approx 0$. The ratio
\(\sigma_3/\sigma_2^3 \approx 1\) normalizes the variance and parabolic drift, while
\(x_{\max}/\sigma_2 \approx 0\) ensures that each individual vertex is negligible asymptotically and \(q-\sigma_2^{-1} \approx t\) keeps the graph in the
critical window.  Under some assumptions that confine the admissible graph parameters to a uniform envelope, we can write the following uniform moderate deviation estimate for the largest component size of the weighted rank-one random graph, which is crucial in our proof of the lower bound~\eqref{eq:sharp-lower-half}. Note that for weighted graphs $|\cdot|$ refers to the size of the corresponding component rather than the number of vertices in it.

\begin{theorem}[Uniform moderate deviation for weighted rank-one random graph]
\label{thm:weighted-moderate-deviation}
Fix $K_{\mathrm{ent}}<\infty$, and let $A_n \to \infty$ and $\eta_n \to 0,$ as $n \to \infty$. Let $\fA_n^\circ = \fA_n^\circ \left(A_n,\eta_n\right)$ be the class of triples
$(N,\mathbf{x},q)$ consisting of a positive integer $N$, a positive vector
$\mathbf{x}$ of length $N$, and $q>0$, for which
\begin{equation*}
 \max \left( \left|\frac{\sigma_3}{\sigma_2^3}-1\right|,\;
  A_n\frac{x_{\max}}{\sigma_2}, \;
  \frac{|q-\sigma_2^{-1}|}{A_n} \right) \le \eta_n.
\end{equation*}
Define the entropy-restricted class
\begin{equation*}
  \fA_n = \fA_n \left(K_{\mathrm{ent}}, A_n,\eta_n\right)
  :=\left\{(N,\mathbf{x},q)\in\fA_n^\circ:
    \log N\le K_{\mathrm{ent}}A_n^3\right\}.
\end{equation*}
Then
\begin{equation}
 \lim_{n \to \infty} \sup_{(N,\mathbf{x},q)\in\fA_n}
  \left|
    \frac1{A_n^3}
    \log\mathbb P
      \bigl(|\mathcal{C}_{\max}\left(\mathscr{W}(\mathbf{x},q)\right)|\ge A_n\bigr)
    +\frac18
  \right| = 0.
  \label{eq:weighted-uniform-md}
\end{equation}
More generally, we have the following uniform lower bound
for all nonempty $\fA_n^\circ$, for all sufficiently large $n$,
\begin{equation}
  \liminf_{n\to\infty}
  \inf_{(N,\mathbf{x},q)\in\fA_n^\circ}
  \frac1{A_n^3}
  \log\mathbb P
    \bigl(|\mathcal{C}_{\max}\left(\mathscr{W}(\mathbf{x},q)\right)|\ge A_n\bigr)
  \ge-\frac18.
  \label{eq:weighted-uniform-lower}
\end{equation}
\end{theorem}

We shall only use the uniform lower bound in~\eqref{eq:weighted-uniform-lower} from~\Cref{thm:weighted-moderate-deviation} to prove the lower bound~\eqref{eq:sharp-lower-half}. Proving the matching upper bound in~\eqref{eq:weighted-uniform-md} requires considerable additional effort, without any direct contribution to the proof of the main result of this paper. Nevertheless, we include the moderate deviation estimate in~\Cref{thm:weighted-moderate-deviation} in its full strength as it may be useful in related future applications.

Large and moderate deviations for component sizes of sparse random graphs have been studied extensively. For the critical Erd\H{o}s--R\'enyi graph, \cite{Puh05} obtained moderate deviation asymptotics for the sizes of the connected components and their excess edges, using ``the
method of stochastic processes". For sparse Erd\H{o}s--R\'enyi and inhomogeneous graphs, \cite{AKP21, AKLP23} derived large-deviation principles for the empirical measure of all component sizes, distinguishing components of finite order (microscopic), of order $n$ (macroscopic), and of intermediate (mesoscopic) order. On the mesoscopic scale, which contains the largest component of a
critical graph, these works track only the total mass of all such components. Related works include large deviations for the exploration process of the configuration model~\cite{BBDW22} and tail asymptotics for the largest component of critical rank-one graphs with power-law weights~\cite{vdHKvL18}. The novelty of~\Cref{thm:weighted-moderate-deviation} lies in its uniformity: the estimate~\eqref{eq:weighted-uniform-md} holds simultaneously over all triples $(N, \mathbf{x}, q)$ in the class $\fA_n$, and the lower bound~\eqref{eq:weighted-uniform-lower} over the whole envelope
$\fA_n^\circ$, with no assumption that the weights converge to a limiting profile. This uniformity is precisely what allows us to handle the random, configuration-dependent weights arising from the common
core decomposition.

\subsection{Notations and organization}
We introduce some notations used throughout this paper. For any natural number $N$, the set $\left\{1,\ldots, N \right\}$ is denoted by $[N]$. For two sequences of positive real numbers $(a_n)_{n \geq 1}$ and $(b_n)_{n \geq 1}$, the notations $a_n=O(b_n), a_n=o(b_n), a_n \gg b_n$ will refer to the situations where $a_n/b_n$ is bounded, $a_n/b_n \to 0$ and $a_n/b_n \to \infty$ as $n \to \infty$, respectively. We write $a_n \sim b_n$ for two sequences of real numbers when $a_n/b_n \to 1$ as $n \to \infty$.

On the space of real-valued functions on $[0,\infty)$, the notation $\|\cdot\|_{\infty}$ will denote the uniform norm whereas $\|\cdot \|_{\infty,T}$ will denote the uniform norm restricted to $[0,T]$. For functions $f:[0,\infty) \to \mathbb{R}$, we shall abuse the notation frequently to write $f$ while referring to its restriction on $[0,T]$, the reference will be clear from the context. $\mathbb D([0,\infty))$ and $\mathbb C([0,\infty))$ will denote the set of functions on $[0,\infty)$ with  c\`adl\`ag and continuous paths, respectively. The former will be equipped with the Skorokhod topology, while the latter with the local uniform topology; although we shall consider the local uniform topology on the former quite a few times with explicit mention of this change. $\mathbb D_0([0,\infty))$ and $\mathbb C_0([0,\infty))$ will be the collection of the functions in $\mathbb D([0,\infty))$ and $\mathbb C([0,\infty))$, respectively, which start from $0$. We define $\mathbb D([0,T]),\mathbb C([0,T]), \mathbb D_0([0,T])$ and $\mathbb C_0([0,T])$ in a similar fashion. The notation $\mathcal{AC}([0,T])$ will denote the set of all absolutely continuous functions on $[0,T]$.

For any graph $g$ on the vertex set $[n]$ and any potential edge $e=\left\{i,j\right\}$ with $i \neq j \in [n]$, we write $g(e)=1$ if the edge $e$ is present in $g$ and write $g(e)=0$ otherwise. For a graph $g$, its number of connected components will be denoted by $N(g)$ and we write $\mathcal{C}_1(g), \ldots, \mathcal{C}_{N(g)}(g)$ to denote the components, while $\mathcal{C}_{\max}(g)$ will denote the largest component. The notation $|\cdot|$ will refer to the size of the components, which is equal to the number of vertices in it for unweighted graphs and equal to the total weight of all the vertices in it for weighted graphs.

The rest of the paper is organized as follows : We prove the upper bound~\eqref{eq:sharp-upper-half} in~\Cref{sec:dynamic-upper} and then complete the proof of~\Cref{thm:sharp-dynamical-maximum} by establishing the lower bound~\eqref{eq:sharp-lower-half} in~\Cref{sec:dynamic-lower} using~\Cref{thm:weighted-moderate-deviation}. We then proceed to prove~\Cref{thm:weighted-moderate-deviation} in~\Cref{sec:moderate-deviation}. Some auxiliary tools which are needed along the way are stated and proved in~\Cref{sec:appendix}.

\section{Proof of the upper bound in~\texorpdfstring{\Cref{thm:sharp-dynamical-maximum}}{Theorem \getrefnumber{thm:sharp-dynamical-maximum}}}
\label{sec:dynamic-upper}

This section proves the upper bound in~\Cref{thm:sharp-dynamical-maximum}. As mentioned earlier, the proof follows exactly the same arguments made by~\cite{RobertsSengul}. We decided to revisit the proof for the sake of completeness and also to emphasize an improved asymptotic tail bound for $M_n$, stated in the following proposition, which might be useful in other related problems.

\begin{proposition}
\label{prop:optimized-dynamical-upper-tail}
Let $A_n\to\infty$ with $A_n=o(n^{1/12})$.  Then
\begin{equation}
  \mathbb P(M_n\ge A_n n^{2/3})
  \le
  \left(\frac{2e}{3\sqrt{2\pi}}+o(1)\right)
  n^{1/3}A_n^{1/2}e^{-A_n^3/8}.
  \label{eq:optimized-dynamical-upper}
\end{equation}
In particular, for any $\omega_n \to \infty$, we have $\mathbb P(M_n\ge B_n n^{2/3})\to0$, where
\begin{equation*}
  B_n^3 =\frac83\log n+\frac43\log\log n +\omega_n, \;\forall \; n \geq 3.
\end{equation*}
\end{proposition}

The key ingredient in the proof of~\Cref{prop:optimized-dynamical-upper-tail} is the tail bound derived by~\cite{RobertsStatic} for the size of the largest component in an Erd\H{o}s--R\'enyi graph within the critical window. For any $\lambda \in \mathbb{R}$, let $p_{n, \lambda}=n^{-1}+\lambda n^{-4 / 3}$, and define
$$
\begin{gathered}
\mathcal{G}_\lambda(x):=\frac{x^3}{8}-\frac{\lambda x^2}{2}+\frac{\lambda^2 x}{2}=\frac{x}{8}(x-2 \lambda)^2, \\
\mathcal{E}_1=\mathcal{E}_1(k, n, \lambda)=\frac{k^4}{n^3}+\frac{|\lambda|}{n^{1 / 12}}+\frac{|\lambda|^3 k}{n}+\frac{n^{2 / 3}}{k}+\frac{1}{n^{1 / 10}}, \; \; \mathcal{E}_2=\mathcal{E}_2(n)=n^{1 / 4} e^{-n^{1 / 4} / 80}.
\end{gathered}$$

\begin{theorem}{\label{thm:roberts-stat-tail}} \cite[Theorem~1(b)]{RobertsStatic} Suppose
\begin{equation*}
  -n^{1/12}\le\lambda_n\le\frac15n^{1/12},
  \qquad
  (3\lambda_n\wedge1)n^{2/3}\le k_n\le n^{3/4}.
\end{equation*}
Consider the near-critical Erd\H{o}s--R\'enyi graph on $n$ vertices and edge probability $p_{n,\lambda_n}.$ Then
\begin{equation*}
  \mathbb P\bigl( |\mathcal{C}_{\max}(\text{ER}(n,p_{n,\lambda_n}))|\ge k_n\bigr)
  =
  \frac{a_n^{1/2}}
       {\sqrt{8\pi}\,\mathcal G_{\lambda_n}'(a_n)}
  e^{-\mathcal G_{\lambda_n}(a_n)}
  \bigl(1+O(\mathcal E_{1}(k_n,n,\lambda_n))\bigr)
  +O(\mathcal E_{2}(n)),
\end{equation*}
where $a_n=k_n/n^{2/3}$.
\end{theorem}

\begin{proof}[Proof of~\Cref{prop:optimized-dynamical-upper-tail}]
    Fix $c >0$ (to be chosen later) and set $h_n := cA_n^{-2}n^{-1/3} \to 0$ as $n \to \infty$. Let
\(J_n:=\lceil h_n^{-1}\rceil\), and set
\[
  I_{j,n}:=[(j-1)h_n,jh_n]\cap[0,1],
  \qquad 1\le j \leq J_n.
\]
In other words, we cover the interval $[0,1]$ with $J_n$ many sub-intervals of size $h_n$, except possibly the last one $I_{J_n,n}$ which has length at most $h_n$. For any $1 \leq j \leq J_n$, let $\bar G^n_{j}$ be the graph obtained by taking union over the graphs $\left\{G^n_t : t \in I_{j,n}\right\}$. In other words, an edge belongs to the union-graph $\bar G^n_{j}$ if and only if it is present at least once during the time interval $I_{j,n}$. We claim that $\bar G^n_j$ follows the law of an  Erd\H{o}s--R\'enyi graph on $n$ vertices and edge probability $r_{n,j}$ given by
$$ r_{n,j} = 1- \left(1-\dfrac1n \right) \exp \left( -\dfrac{|I_{j,n}|}{n}\right), \; 1 \leq j \leq J_n.$$
Indeed, if we fix an edge, by stationarity, it is absent at time $(j-1)h_n$ with
probability \((1-1/n)\).  Its rate-one resampling times at which the new
edge-state is present form a Poisson process with rate $1/n$.  Conditional on
absence at time \((j-1)h_n\), the edge stays absent throughout the interval
exactly when this process has no point on an interval of size $|I_{j,n}|$, an event of probability
\(\exp(-|I_{j,n}|/n)\).  Thus the edge appears in the union-graph $\bar G_j^n$ with probability
\(r_{n,j}\).  Since the underlying edge processes are independent, we get an Erd\H{o}s--R\'enyi law. Moreover, since $|I_{j,n}| \leq h_n$, we have
\begin{align*}
    0 \leq r_{n,j} \leq 1- \left(1-\dfrac1n \right) \exp \left( -\dfrac{h_n}{n}\right) = \dfrac{1}{n} + \left(1-\dfrac1n \right) \left[1-\exp \left( -\dfrac{h_n}{n}\right)\right] \leq \dfrac{1}{n} + \dfrac{h_n}{n}.
\end{align*}
In other words, each $\bar G_{j}^n$ is dominated in law by a near-critical Erd\H{o}s--R\'enyi graph with edge probability $p_{n,\lambda_n}$ where $\lambda_n=h_nn^{1/3}=cA_n^{-2}.$

Since the intervals $\left\{I_{j,n} : 1 \leq j \leq J_n\right\}$ covers $[0,1]$, on the event $\{M_n\ge A_n n^{2/3}\}$, some $\bar G^n_j$ must have a component containing at least
\(k_n=\lceil A_n n^{2/3}\rceil\) vertices.   Monotonicity in the edge probability and union bound, therefore, yield
\begin{equation}
  \mathbb P(M_n\ge A_n n^{2/3})
  \le
  J_n\,
  \mathbb P\bigl( |\mathcal{C}_{\max}(\text{ER}(n,p_{n,\lambda_n}))|\ge k_n\bigr).
  \label{eq:interval-cover-union-bound}
\end{equation}
We now intend to apply~\Cref{thm:roberts-stat-tail} to estimate the RHS of~\eqref{eq:interval-cover-union-bound}. Since $A_n \to \infty$ and $A_n=o(n^{1/12})$, it is easy to check that the growth conditions on $\lambda_n$ and $k_n$ are satisfied for large enough $n$. Moreover, we have $a_n = k_nn^{-2/3} = A_n + O(n^{-2/3})$; therefore
\begin{align*}
    \mathcal{G}_{\lambda_n}(a_n) = \frac{a_n^3}{8}-\frac{\lambda_n a_n^2}{2}+\frac{\lambda_n^2 a_n}{2}
    &= \frac{A_n^3}{8}-\dfrac{c}{2}+o(1),
\end{align*}
and
\begin{align*}
    \mathcal{G}^\prime_{\lambda_n}(a_n) = \frac{3a_n^2}{8}-\lambda_na_n+\frac{\lambda_n^2}{2} &= \frac{3A_n^2}{8}(1+o(1)).
\end{align*}
Note that the choice of $h_n$ was made  such that the leading order exponent of the decay rate is $A_n^3/8$ with a constant shift.  Moreover, $A_n=o(n^{1/12})$ guarantees that
\begin{align*}
  \mathcal E_{1}(k_n,n,\lambda_n)
  &=
  O\left(
    A_n^4n^{-1/3}
    +A_n^{-2}n^{-1/12}
    +A_n^{-5}n^{-1/3}
    +A_n^{-1}
    +n^{-1/10}
  \right)
  =o(1),
\end{align*}
Combining all these estimates in~\eqref{eq:interval-cover-union-bound} and using~\Cref{thm:roberts-stat-tail}, we obtain
\begin{align}
    \mathbb P(M_n\ge A_n n^{2/3}) & \leq h_n^{-1} \dfrac{A_n^{1/2}(1+o(1))}{\sqrt{8\pi}\,\frac38A_n^2(1+o(1))} \exp\left(-\frac18A_n^3 +\dfrac{c}{2}\right)(1+o(1)) + h_n^{-1}O(\mathcal{E}_2(n)) \nonumber \\
    & = \left(\dfrac{4}{3\sqrt{2\pi}} \dfrac{e^{c/2}}{c}+o(1)\right) n^{1/3}A_n^{1/2}\exp\left(-\frac18A_n^3\right) + O(A_n^2n^{7/12}e^{-n^{1/4}/80}) \nonumber \\
    &= \left(\dfrac{4}{3\sqrt{2\pi}} \dfrac{e^{c/2}}{c}+o(1)\right) n^{1/3}A_n^{1/2}\exp\left(-\frac18A_n^3\right), \label{eq:before-c-opt}
\end{align}
where the last line again follows from the fact that $A_n=o(n^{1/12}).$ We now optimize the RHS of~\eqref{eq:before-c-opt} with respect to $c$. It is easy to check that the map $c \mapsto e^{c/2}/c$ attains its unique minimum at $c=2$. Plugging-in this optimal value in~\eqref{eq:before-c-opt}, we conclude the proof of~\eqref{eq:optimized-dynamical-upper}.

Now, let
\(\omega_n\to\infty\) and \(B_n\) be as in the statement of
\Cref{prop:optimized-dynamical-upper-tail}.  Set
\begin{equation*}
  \widetilde\omega_n:=\omega_n \wedge \log n,
  \qquad
  \widetilde B_n^3
  :=\frac83\log n
    +\frac43\log\log n
    +\widetilde\omega_n.
\end{equation*}
Then \(\widetilde\omega_n\to\infty\),
\(\widetilde B_n\le B_n\), and
\(\widetilde B_n=O((\log n)^{1/3})=o(n^{1/12})\).  The upper bound from~\eqref{eq:optimized-dynamical-upper}, therefore, yields
\begin{equation*}
  \begin{aligned}
   \mathbb P(M_n\ge B_n n^{2/3})  \leq  \mathbb P(M_n\ge\widetilde B_n n^{2/3})=
    O\left(n^{1/3}\widetilde B_n^{1/2}e^{-\widetilde B_n^3/8}\right)
    =O\left(\frac{\widetilde B_n^{1/2}}{(\log n)^{1/6}}e^{-\widetilde\omega_n/8}\right)=o(1).
  \end{aligned}
\end{equation*}
This completes the proof.
\end{proof}

\begin{proof}[Proof of the upper bound in~\Cref{thm:sharp-dynamical-maximum}]
It now follows directly from~\Cref{prop:optimized-dynamical-upper-tail} with the choice $B_n=\beta(\log n)^{1/3}$ for any $\beta > \beta^\star=(8/3)^{1/3}.$
\end{proof}

\section{Proof of the lower bound in~\texorpdfstring{\Cref{thm:sharp-dynamical-maximum}}{Theorem \getrefnumber{thm:sharp-dynamical-maximum}}}
\label{sec:dynamic-lower}

In this section, we shall complete the proof of the lower bound~\eqref{eq:sharp-lower-half} by combining the idea of common core decomposition from~\cite{LubetzkyPeled} and the moderate deviation result for weighted random graphs in~\Cref{thm:weighted-moderate-deviation}. We start by explaining how the common core decomposition works for two coupled Erd\H{o}s--R\'enyi random graphs and then borrow a result from~\cite{LubetzkyPeled} which provides a typical set for the barely subcritical common core subgraph $H^n_{t,t+h_n}$ for the Erd\H{o}s--R\'enyi random graph pair $(G^n_t, G^n_{t+h_n})$ with $h_n \gg n^{-1/3}$. We then proceed to use~\Cref{thm:weighted-moderate-deviation} to get a lower bound on the probability of $G^n_{t+h_n}$ having an extreme component conditional on $G^n_t$. Finally, we complete the proof using a standard Markov chain hitting probability computation based on one-step success probabilities. Throughout this section, for any graph $g$ on the vertex set $[n]$, we shall use $\mathbf{x}(g) = (x_i(g))_{i=1}^{N(g)}$ to denote the normalized component spectrum: $x_i(g):= n^{-2/3}|\mathcal{C}_i(g)|$, for all $1 \leq i \leq N(g)$. Further, we define
$$ \sigma_r(g) := \sum_{i=1}^{N(g)} (x_i(g))^r, \; \forall \; r>0; \;\; x_{\max}(g)
:= \max_{1\le i \le N(g)} x_i(g).$$

\subsection{Common core decomposition}
Consider an Erd\H{o}s--R\'enyi random graph $G \sim \text{ER}(n,p)$ for some $p \in (0,1)$. For any $\varepsilon \in (0,1)$, let $G^{\varepsilon}$ be the  Erd\H{o}s--R\'enyi graph obtained by resampling each edge of $G$ independently with probability $\varepsilon$. Now we set
$$p_0 := \dfrac{p(1-\varepsilon)}{1-\varepsilon p} \in (0,1),\;\; p_1 = \varepsilon p \in (0,1), $$
and let $G_0 \sim \text{ER}(n,p_0)$. Conditional on $G_0$, let $G_1$ and $G_1^\prime$ be independent outcomes of sprinkling on $G_0$ :
$$ G_1(e) = \begin{cases}
    1, &\text{ if } G_0(e)=1, \\
    \text{Ber}(p_1), & \text{ if } G_0(e)=0,
\end{cases}$$
independently among the edges where $G_0(e)=0$, and similarly, via another set of independent $\text{Ber}(p_1)$ variables, for $G_1^\prime$. With the aid of a little algebra, ~\cite{LubetzkyPeled} showed that $(G,G^{\varepsilon})$ has the same law as $(G_1, G_1^\prime)$. The graph $G_0$ can be thought of as the common core of the Erd\H{o}s--R\'enyi graph pair $(G_1,G_1^\prime).$

For our application, we fix a sequence $h_n \to 0$ such that $h_n \gg n^{-1/3}$. For any $t \in [0,1)$, we look at the process at time $t$ and $t+h_n$ (which is at most $1$ for large enough $n$). We have $G_t^n \sim \text{ER}(n,1/n)$ and $G_{t+h_n}^n$ is obtained from $G_t^n$ by resampling each of its edges independently with probability $\varepsilon_n := 1-\exp(-h_n) \sim h_n.$ Define,
\begin{equation}{\label{eq:core-prob}}
    p_{0,n}:= \dfrac{(1-\varepsilon_n)/n}{1-\varepsilon_n/n} = \frac1n-\dfrac{\varepsilon_n}{n} \dfrac{1-1/n}{1-\varepsilon_n/n} = \frac1n-\dfrac{h_n}{n}(1+o(1)), \;\; p_{1,n} := \varepsilon_n/n.
\end{equation}
The common core decomposition construction tells us that there is a coupling $(\bar G^n_t, \bar G^n_{t+h_n})$ of $(G^n_t, G^n_{t+h_n})$, which can be obtained by independent sprinkling on $H^n_{t,t+h_n}$ with probability $p_{1,n}$ where $H^n_{t,t+h_n} \sim \text{ER}(n,p_{0,n}).$ The graph $H^n_{t,t+h_n}$ acts as the common core subgraph of the coupling $(\bar G^n_t, \bar G^n_{t+h_n})$ and it is barely subcritical in the sense that it falls to the left of the critical window which can be seen from~\eqref{eq:core-prob}, as $n^{4/3}(p_{0,n}-1/n) \to - \infty$.

We now turn our attention to examine how the components of $H_{t,t+h_n}^n$ evolve to generate the components of $\bar G^n_{t+h_n}$. We note that, fresh sprinkled edges join distinct components of the common core with probabilities determined by the product of their masses. To see this, %
note that during the sprinkling, edges added inside a component do not change the component partition; hence for $1 \leq i \neq j \leq N\left(H_{t,t+h_n}^n\right)$, there are $|\mathcal{C}_i(H^n_{t,t+h_n})||\mathcal{C}_j(H^n_{t,t+h_n})|$ potential edges between the $i$-th and the $j$-th component of $H^n_{t,t+h_n}$. These two components merge if and only if at least one of these potential edges appear after sprinkling; and hence,
conditional on the core $H^n_{t,t+h_n}$, these two components merge after sprinkling with probability
$$ 1-(1-p_{1,n})^{|\mathcal{C}_i(H^n_{t,t+h_n})|\,|\mathcal{C}_j(H^n_{t,t+h_n})|} = 1-(1-p_{1,n})^{n^{4/3}x_i(H^n_{t,t+h_n})x_j(H^n_{t,t+h_n})}.$$
If we set  $q_n:=-n^{4/3}\log(1-p_{1,n})$, it follows that the component structure of $\bar G^n_{t+h_n}$, conditional on the core $H^n_{t,t+h_n}$, is equal in distribution to the component structure of $\mathscr{W}(\mathbf{x}(H^n_{t,t+h_n}),q_n)$.
Here we have used the observation that relevant edge sets are disjoint for different unordered pairs of components, so the events that at least one of these new sprinkled edges joins two distinct components directly are independent across different pairs. In particular, we conclude that
{\begin{equation}\label{eq:weight-rep}
   \mathcal{L} \left(n^{-2/3}| \mathcal{C}_{\max}(\bar G^n_{t+h_n})| \; \Big \rvert H^n_{t,t+h_n}\right) =
   \mathcal{L} \left( |\mathcal{C}_{\max}\left( \mathscr{W}(\mathbf{x}(h),q_n)\right)|\right)|_{\{h=H^n_{t,t+h_n}\}}.
\end{equation}}
These observations were also recorded in~\cite[eq.(4.2),(4.3)]{LubetzkyPeled}. To analyze the RHS of~\eqref{eq:weight-rep}, we wish to apply~\Cref{thm:weighted-moderate-deviation}. This requires some estimates on the component structure $\mathbf{x}(H^n_{t,t+h_n})$ of the common core graph $H^n_{t,t+h_n} \sim \text{ER}(n,p_{0,n})$. The following result, proved in~\cite[Lemma 4.2]{LubetzkyPeled}, serves that purpose.

\begin{lemma}\cite[Lemma 4.2]{LubetzkyPeled}{\label{lem:size-estim}}
    Consider $p_{0,n}$ and $p_{1,n}$ as defined in~\eqref{eq:core-prob} with $\varepsilon_n \in (0,1)$ satisfying $\varepsilon_n \gg n^{-1/3}$ and $q_n = -n^{4/3}\log(1-p_{1,n})$. Let $H^n \sim \text{ER}(n,p_{0,n})$. Then, with probability going to $1$, we have
    $$ \Big \rvert \dfrac{\sigma_3(H^n)}{(\sigma_2(H^n))^3} -1 \Big \rvert < (\varepsilon_n^3n)^{-1/5}, \; \Big \rvert q_n- \dfrac{1}{\sigma_2(H^n)} \Big \rvert < (\varepsilon_n^3n)^{-1/15}, \; \;  \Big \rvert \dfrac{x_{\max}(H^n)}{\sigma_2(H^n)}  \Big \rvert < 4(\varepsilon_n^3n)^{-1/3}\log(\varepsilon_n^3n),$$
    as $n \to \infty$.
\end{lemma}

\subsection{One-step success probability of having an extreme component}
\label{subsec:one-step}
In this subsection, we shall combine the common core decomposition with the moderate deviation result from~\Cref{thm:weighted-moderate-deviation} to obtain a lower bound on the probability of $G_{t+h_n}$ having an extreme component, conditional on $G^n_t$, for a suitable choice of $h_n$.

Fix $\alpha \in (0,1/3)$, $h_n = n^{-\alpha}$ and $\beta \in (0,\infty)$. Set $\varepsilon_n = 1-\exp(-h_n)\sim h_n$ and $A_n = \beta(\log n)^{1/3}$. Note that $A_n \to \infty$, $\varepsilon_n^3 n \sim h_n^3 n =n^{1-3\alpha} \to \infty$ and
$$ \eta_n := \max \left( (\varepsilon_n^3n)^{-1/5}, A_n^{-1}(\varepsilon_n^3n)^{-1/15}, 4A_n (\varepsilon_n^3n)^{-1/3}\log(\varepsilon_n^3n)\right) \to 0,$$
as $n \to \infty.$ For $n \geq 1$, let $\mathscr{H}_n$ be the collection of all (simple) graphs $g$ on the vertex set $[n]$ satisfying the following properties stated in~\Cref{lem:size-estim} :
\begin{equation}{\label{eq:def-H}}
   \Big \rvert \dfrac{\sigma_3(g)}{(\sigma_2(g))^3} -1 \Big \rvert < (\varepsilon_n^3n)^{-1/5}, \; \Big \rvert q_n- \dfrac{1}{\sigma_2(g)} \Big \rvert < (\varepsilon_n^3n)^{-1/15}, \; \;  \Big \rvert \dfrac{x_{\max}(g)}{\sigma_2(g)}  \Big \rvert < 4(\varepsilon_n^3n)^{-1/3}\log(\varepsilon_n^3n),
\end{equation}
where $q_n = -n^{4/3}\log(1-p_{1,n})$ and $p_{0,n},p_{1,n}$ are defined as in~\eqref{eq:core-prob}. From~\Cref{lem:size-estim}, it is immediate that $\kappa_n := \mathbb{P}(H^n_{t,t+h_n} \notin \mathscr{H}_n) \to 0$, as $n \to \infty$ for any fixed $t \in [0,1).$ Note that $\kappa_n$ does not depend on the value of $t$ due to the stationarity of the process.

Recall now the definition of the envelope class $\fA_n^\circ=\fA_n^\circ(A_n, \eta_n)$ from~\Cref{thm:weighted-moderate-deviation}. %
From the definition of $\eta_n$, we must have $(N(g), \mathbf{x}(g), q_n) \in \fA_n^\circ(A_n, \eta_n)$ for all $g \in \mathscr{H}_n$. In particular, the lower bound~\eqref{eq:weighted-uniform-lower} in ~\Cref{thm:weighted-moderate-deviation} now implies that
\begin{equation*}
 \delta_n := \inf_{g \in \mathscr{H}_n}  \frac1{A_n^3}
    \log\mathbb P
      \bigl(|{\mathcal{C}_{\max}}\left(\mathscr{W}(\mathbf{x}(g),q_n)\right)|\ge A_n\bigr)
    +\frac18,
\end{equation*}
satisfies $\liminf_{n \to \infty} \delta_n \geq 0$.
We can now apply~\eqref{eq:weight-rep} to conclude that
\begin{align}
 \mathbb P\Bigl(n^{-2/3}|\mathcal{C}_{\max}\left(\bar G^n_{t+h_n}\right)|\ge A_n \Big \rvert H^n_{t,t+h_n} \Bigr) &= \mathbb P
      \Bigl(|{\mathcal{C}_{\max}}\left(\mathscr{W}(\mathbf{x}\left(H^n_{t,t+h_n}\right),q_n)\right)|\ge A_n \Big \rvert H^n_{t,t+h_n} \Bigr) \nonumber\\
      & \geq \exp\left(-A_n^3(1/8-\delta_n)\right)\mathbbm{1}_{(H^n_{t,t+h_n} \in \mathscr{H}_n)} \nonumber \\
      &= n^{-\beta^3(1/8-\delta_n)}\mathbbm{1}_{(H^n_{t,t+h_n} \in \mathscr{H}_n)}.\label{eq:one-step-cond1}
\end{align}
To transform the estimate~\eqref{eq:one-step-cond1} into a one-step success probability conditional on $\bar G_t^n$, we define $\mathscr{T}_n$ to be the set of all (simple) graphs $g$ on the vertex set $[n]$ satisfying $\mathbb{P} \left(H^n_{t,t+h_n} \in \mathscr{H}_n \mid \bar G^n_t =g\right) \geq 1/2.$ Note that
\begin{align}
  2\kappa_n = 2 \mathbb{P} \left(H^n_{t,t+h_n} \notin \mathscr{H}_n\right) &= 2 \mathbb{E} \left[ \mathbb{P} \left(H^n_{t,t+h_n} \notin \mathscr{H}_n \mid \bar G^n_t \right)\right]
  & \ge 2 \mathbb{E} \left[ \frac12 \mathbbm{1}_{(\bar G^n_t \notin \mathscr{T}_n)} \right] = \mathbb{P}\left( G_t^n \notin \mathscr{T}_n\right). \label{eq:one-step-cond2}
\end{align}
In particular, $\mathbb P\left( G_t^n \in \mathscr{T}_n\right) \geq 1-2\kappa_n$. On the other hand, conditioned on $H_{t,t+h_n}^n$, independent sprinkling of fresh edges produces $\bar G^n_t$ and $\bar G^n_{t+h_n}$; therefore, the law of $\bar G^n_{t+h_n}$ conditioned on $(\bar G^n_t, H^n_{t,t+h_n})$ depends only on $H^n_{t,t+h_n}$. This yields
\begin{align}
   \mathbb P\Bigl(n^{-2/3}|\mathcal{C}_{\max}\left(  G^n_{t+h_n}\right)|\ge A_n \Big \rvert G^n_t=g \Bigr)  &=  \mathbb P\Bigl(n^{-2/3}|\mathcal{C}_{\max}\left(\bar  G^n_{t+h_n}\right)|\ge A_n \Big \rvert \bar G^n_t=g \Bigr) \nonumber \\
   & = \mathbb E \Bigl[ \mathbb P\left(n^{-2/3}|\mathcal{C}_{\max}\left(\bar G^n_{t+h_n}\right)|\ge A_n \Big \rvert H^n_{t,t+h_n} \right)\Big \rvert \bar G^n_t=g \Bigr] \nonumber \\
   & \geq n^{-\beta^3(1/8-\delta_n)} \mathbb{P} \left(H^n_{t,t+h_n} \in \mathscr{H}_n \mid \bar G^n_t =g\right) \nonumber \\
   & \geq \frac12n^{-\beta^3(1/8-\delta_n)}, \label{eq:one-step-cond3}
\end{align}
for any $g \in \mathscr{T}_n$. {This bound is used in the proof of~\eqref{eq:sharp-lower-half} given below,
through Lemma~\ref{lem:deterministic-time-hazard}, to show that an
extreme component appears at one of the sampled times with high probability.}

\subsection{Proof of the lower bound in~ \texorpdfstring{\Cref{thm:sharp-dynamical-maximum}}{Theorem \getrefnumber{thm:sharp-dynamical-maximum}}}
We now complete the proof of the lower bound~\eqref{eq:sharp-lower-half} using a standard Markov chain hitting probability estimate, stated and proved as~\Cref{lem:deterministic-time-hazard} in~\Cref{sec:appendix}, along with~\eqref{eq:one-step-cond2} and~\eqref{eq:one-step-cond3}. Choose $\beta < \beta^\star=(8/3)^{1/3}$ and $ \alpha \in (\beta^3/8,1/3)$. Define $h_n, A_n$ and $\mathscr{T}_n$ as in~\Cref{subsec:one-step}. If $J_n := \lfloor h_n^{-1} \rfloor$, the process $\left\{G^n_{jh_n} : 0 \leq j \leq J_n\right\}$ is a stationary time-homogeneous Markov chain. Combining~\eqref{eq:one-step-cond2} and~\eqref{eq:one-step-cond3} with~\Cref{lem:deterministic-time-hazard}, we obtain
\begin{align}
    \mathbb P\Bigl(|\mathcal{C}_{\max}\left(  G^n_{jh_n}\right)| < \beta n^{2/3}(\log n)^{1/3}, \; \forall \; 1 \leq j \leq J_n \Bigr) & \leq 4\kappa_n + \left(1- \frac12n^{-\beta^3(1/8-\delta_n)}\right)^{J_n/2} \nonumber \\
    & \leq 4 \kappa_n + \exp \left(-\frac14 J_n n^{-\beta^3(1/8-\delta_n)}\right). \label{eq:lower-prob-es}
\end{align}
Recall that $\kappa_n \to 0$, $\liminf_{n \to \infty} \delta_n \geq 0$; therefore
$$ J_n n^{-\beta^3(1/8-\delta_n)} \sim \dfrac{1}{h_n} n^{-\beta^3(1/8-\delta_n)}  = n^{\alpha-\beta^3/8+\beta^3\delta_n} \to \infty,$$
since $\alpha > \beta^3/8$ by our choice. This shows that the right hand side of~\eqref{eq:lower-prob-es} converges to $0$. We can now complete the proof by observing that
$$ \mathbb P\left( M_n < \beta n^{2/3}(\log n)^{1/3} \right) \leq \mathbb P\Bigl(|\mathcal{C}_{\max}\left(  G^n_{jh_n}\right)| < \beta n^{2/3}(\log n)^{1/3}, \; \forall \; 1 \leq j \leq J_n \Bigr). \hfill \qed$$

\section{Proof of moderate deviation result in~\texorpdfstring{\Cref{thm:weighted-moderate-deviation}}{Theorem \getrefnumber{thm:weighted-moderate-deviation}}}
\label{sec:moderate-deviation}

This section is devoted to the proof of the uniform moderate deviation result for the largest component size of a weighted random graph model, as stated in~\Cref{thm:weighted-moderate-deviation}. We start by recalling a simultaneous breadth-first exploration of the components for the weighted random graph model, introduced by~\cite{Limic}. We then proceed to prove in Theorem \ref{thm:ldp-Z} a moderate deviation result for this exploration process.  The proof of~\Cref{thm:weighted-moderate-deviation} then follows from this moderate deviation result by exploiting the connection between the component sizes of the random graph and the excursions of the exploration process. {The moderate-deviation principle in Theorem \ref{thm:ldp-Z} is based on the variational representation for Poisson random measures of~\cite{BudhirajaDupuisMaroulas2011}.}

The approach of deriving rare-event asymptotics for random graphs from a
large deviation principle for an associated exploration process has been
developed in~\cite{Puh05} for the Erd\H{o}s--R\'enyi graph and
in~\cite{BBDW22} for the configuration model; here we carry it out for the
weighted rank-one graph, uniformly over the class of admissible parameters.

\subsection{Simultaneous breadth-first exploration}
Recall the definition of the weighted random graph model $\mathscr{W}(\mathbf{x},q)$ for a positive sequence $\mathbf{x}=(x_1,\ldots,x_N)$ and positive number $q$ : This is a graph on the vertex set $[N]$ in which the edge connecting vertex $i$ and $j$ is present with probability $1-\exp(-qx_ix_j)$, independently  of all other edges, for $i \neq j$. \cite{Aldous} provided the following coupling construction of  $\left\{ \mathscr{W}(\mathbf{x},q) : q >0 \right\}$ : To the edge connecting vertex $i$ and $j$ (for $i \neq j \in [N]$), we attach an exponential clock $E_{ij}\sim \text{Exp}(\text{rate}=x_ix_j)$, independently of all other edges and we let $\mathscr{W}(\mathbf{x},q)$ contain the edge $\left\{i,j\right\}$ precisely when $E_{ij} \leq q$. The validity of this coupling can be checked easily by properties of the exponential random variables. Recall that the component sizes in this weighted graph model are the sums of the weights of the vertices in the particular connected components : $w(\mathcal{C})=\sum_{i \in \mathcal{C}} x_i$. ~\cite[Section 1.5]{Aldous} also showed that in the aforementioned coupling construction, as $q$ increases, the vector of decreasing component sizes of $\mathscr{W}(\mathbf{x},q)$ forms the finite \emph{multiplicative coalescent} started from the ordered vector of $\mathbf{x}$. This means that at any given time, two current components of sizes $a$ and $b$ merge at the rate $ab$.  We refer to the works of~\cite{Aldous}, \cite{AldousLimic1998} and~\cite{Limic} for more details on the properties of the multiplicative coalescents.

Based on the coupling construction, ~\cite{Aldous} introduced a breadth-first exploration process to discover the connected components of $\mathscr{W}(\mathbf{x},q)$ for a fixed $q$. The component sizes were given by the excursions of this process over its past minima. ~\cite{Limic} generalized this construction which encodes the component sizes of $\mathscr{W}(\mathbf{x},q)$ for all values of $q>0$. We now proceed to explain this simultaneous breadth-first walk exploration process introduced by~\cite{Limic}. Let
\begin{equation}\label{eq:breadth-first}
\left\{
\begin{aligned}
    & \xi_i \stackrel{\text{ind}}{\sim} \text{Exp}\left(\text{rate}=x_i\right), \quad 1 \leq i \leq N, \\
    & Z(s) := -s+\sum_{i=1}^N x_i \mathbbm{1}_{(\xi_i \leq qs)},
      \qquad R(s) := Z(s) - \inf_{u \in [0,s]} Z(u), \;  \;\; \forall\, s \geq 0.
\end{aligned}
\right.
\end{equation}
The walk \(Z\) starts at $Z(0)=0$, has unit negative drift and one positive jump of size \(x_i\)
at time \(\xi_i/q\) and $R$ is the reflection of the process $Z$ at $0$. Recall $\mathbb{D}_{0}([0,\infty))$, which is the collection of all c\`adl\`ag functions on $[0,\infty)$ which starts from $0$. The exploration process $Z$ and its reflection $R$ both take values in the space $\mathbb{D}_{0}([0,\infty))$. We also define an excursion above $0$ for such c\`adl\`ag functions.

\begin{definition}
    Let $g:[0,\infty)\to[0,\infty)$ be c\`adl\`ag with $g(0)=0$, set $g(0-):=0$ and
$h(s):=\min\{g(s-),g(s)\}$. An \emph{excursion $\gamma$ of $g$ over $0$} is an
interval $[\ell(\gamma),r(\gamma)]$ with $0\le\ell(\gamma)<r(\gamma)<\infty$ such that
$h(\ell(\gamma))=h(r(\gamma))=0$ and $h(s)>0$ for all $s\in(\ell(\gamma),r(\gamma))$.

An \emph{excursion segment} of $g$ is an interval $[a,b] \subseteq [0,\infty)$, $a<b$, with $h(s)>0$
for all $s\in(a,b)$.
\end{definition}

\begin{remark}
    The definition above is a modification of the definition of excursions above $0$ for \emph{reflecting inhomogeneous Brownian motion with drift}, given in~\cite{Aldous}, to allow for c\`adl\`ag paths. This definition is consistent with the analysis by~\cite{Limic} for the excursions of the process $R$ in~\eqref{eq:breadth-first}. In this context, we would also like to point out that the term $Z^{\mathbf{x},q}(a_1)$ should be replaced by $Z^{\mathbf{x},q}(a_1-)$ in~\cite[eq.~(2.7)]{Limic} to account for the fact that excursions of $R$ always start with a jump. We have also introduced the concept of \emph{excursion segment}, which will be quite useful in this paper. Note that any non-degenerate closed sub-interval of an excursion is an excursion segment, whereas,  in~\Cref{lem:excursion}, we have established that excursion segments can be extended to excursions, under some mild conditions.
\end{remark}

 Excursions of the reflected process $R$ above $0$ are clearly equivalent to the excursions of $Z$ above its past minima. Note that $Z$ has only finitely many positive jumps and a constant unit negative drift, hence there can only be a finite number of excursions of $R$. The following results, which follow from~\cite[Proposition 1]{Limic} and the discussion in~\cite[Section 1.5]{Aldous}, explain the connection between the component sizes of the weighted random graph $\mathscr{W}(\mathbf{x},q)$ and the excursion lengths of the process $R$.

\begin{theorem}\cite[Proposition 1]{Limic}{\label{thm:simul-breadtg-first}}
    For every finite positive vector $\mathbf{x}$ and every $q>0$, the decreasingly ordered excursion lengths of $R$ above $0$, or equivalently of $Z$ above its past minima, have the same marginal law as the finite multiplicative coalescent started from $\mathbf{x}$ at time $0$ and observed at time $q$.
\end{theorem}

\begin{corollary}{\label{cor:simul-breadtg-first}}
    For every finite positive vector $\mathbf{x}$ and every $q>0$, the decreasingly ordered excursion lengths of $R$ above $0$ have the same law as the decreasingly ordered component sizes of $\mathscr{W}(\mathbf{x},q)$. In particular, for any $A>0$, we have
    $$ \mathbb P\left(|\mathcal{C}_{\max}(\mathscr{W}(\mathbf{x},q))| \geq A \right) = \mathbb P\left(R \text{ has an excursion above $0$ of length at least }A \right).$$
\end{corollary}

\subsection{Large deviation for the exploration process}
This subsection is devoted to the proof of a large deviation principle for the simultaneous breadth-first exploration process introduced earlier. Before stating the large deviation result, we introduce our terminology for the concept.

\begin{definition}{\label{def:ldp}}
   Let $(S,d_S)$ be a metric space and $\left\{Y_n : n \geq 1\right\}$  a sequence of $S$-valued random variables. Let $\left\{b(n) : n \geq 1\right\}$ be a sequence of positive real numbers and $I : S \to [0,\infty]$ be a function with compact sub-level sets.  We say that the sequence $\left\{Y_n : n \geq 1\right\}$ follows a large deviation principle (LDP) in $S$ with speed $b(n)$ and \emph {good} rate function $I$ if the following holds true :
\begin{equation*}\label{ldpdefined}
   \limsup_{n \to \infty} \dfrac{1}{b(n)} \log \mathbb{P} \left( Y_n \in F \right) \leq - \inf_{y \in F} I(y), \;\;  \liminf_{n \to \infty} \dfrac{1}{b(n)} \log \mathbb{P} \left( Y_n \in G \right) \geq -\inf_{y \in G} I(y),
\end{equation*}
for any closed subset $F$ and open subset $G$ of $S$. %
\end{definition}

Recall the notations for the envelope class introduced in~\Cref{thm:weighted-moderate-deviation}. Throughout this subsection, we shall fix $T \in (0,\infty)$, sequences $A_n \to \infty, \eta_n \to 0$ and a sequence of triples $\left\{(N_n,\mathbf{x}_n, q_n) \in \fA^\circ_n(A_n, \eta_n): n \geq 1 \right\}$, with $\mathbf{x}_n = (x_{1,n}, \ldots, x_{N_n,n})$. The quantities $\sigma_{r,n}, x_{\max,n}$ are defined from $\mathbf{x}_n$ in the usual fashion, thus we have
\begin{equation}{\label{eq:defn-fan}}
     \left|\frac{\sigma_{3,n}}{(\sigma_{2,n})^3}-1\right| \leq \eta_n,
  \frac{x_{\max,n}}{\sigma_{2,n}} \leq \dfrac{\eta_n}{A_n} \text{ and }
  \Big \rvert q_n-\dfrac{1}{\sigma_{2,n}} \Big \rvert \le A_n\eta_n.
\end{equation}
Let $Z_n$ be the simultaneous breadth-first walk process associated with the triple $(N_n,\mathbf{x}_n, q_n)$ :
$$ Z_n(s) := -s + \sum_{i=1}^{N_n} x_{i,n}\mathbbm{1}_{(\xi_{i,n} \leq q_ns)}, \; \forall \; s \geq 0, \; \text{ where } \xi_{i,n} \stackrel{\text{ind.}}{\sim} \text{Exp}\left( \text{rate}=x_{i,n}\right), \; i \in [N_n].$$
We define a time-rescaled and normalized version of $Z^n$ as follows :
$$ \bar Z_n(s) := \dfrac{Z_n(A_ns)}{\sigma_{2,n}A_n^2}, \; \forall \; s \geq 0.$$
The following LDP result for the process $\bar Z_n$ is the focus of this subsection.

\begin{theorem}{\label{thm:ldp-Z}}
    For every fixed $T \in (0,\infty)$, the sequence of processes $\left\{\bar Z_n  : n \geq 1 \right\}$ satisfies an LDP on the space $\mathbb{D}([0,T])$, equipped with the Skorokhod topology, with speed $A_n^3$ and good rate function $I_T : \mathbb{D}([0,T]) \to [0,\infty]$ given by
    $$ I_T(f) := \begin{dcases}
        \dfrac12 \int_0^T \left(\dot f(s)+s\right)^2ds, & \text{ if } f(0)=0 \text{ and } f \in \mathcal{AC}([0,T]), \\
        +\infty, & \text{ otherwise}.
    \end{dcases}$$
{The same LDP bounds hold for Borel sets in the Skorokhod topology that are open or closed in the uniform topology.
}
\end{theorem}

\begin{remark}
Since $\bar Z_n$ takes values in $\mathbb D_{0}([0,T])$, the space of all c\`adl\`ag functions on $[0,T]$ starting from $0$, which is closed in $\mathbb D([0,T])$ with respect to both Skorokhod and uniform topologies, the LDP result above will remain unchanged if we replace $\mathbb D([0,T])$ with $\mathbb D_{0}([0,T])$, see~\cite[Lemma 4.1.5]{DemboZeitouni2010}.
\end{remark}

\begin{remark}
    The form of the rate function $I_T$ suggests that, on the exponential scale, the process $\bar Z_n$ behaves like $\bar Z_n(s) \stackrel{d}{\approx} -s^2/2 + A_n^{-3/2} B(s)$, where $B$ is a standard \emph{Brownian motion}. This is indeed true in diffusion scale, as one can check using martingale central limit theorem. See~\cite[Section 5]{Limic} for similar computations.
\end{remark}

{We prove~\Cref{thm:ldp-Z} using the variational representation for Poisson random measures. We first record quantitative bounds on the parameters and identify the deterministic mean, and then apply a general path moderate-deviation result for weighted exponential clocks.}

\begin{lemma}{\label{lem:bounds-on-parameters}}
    We have the following for all $n \geq 1$ with $\eta_n \in (0,1)$ :
\begin{multicols}{2}
\begin{enumerate}[label=(\alph*)]
    \item \label{eq:estim-1} $A_n\sigma_{2,n} \leq \dfrac{\eta_n}{1-\eta_n}$,
    \item \label{eq:estim-2} $|q_n \sigma_{2,n}-1| \leq \dfrac{\eta_n^2}{1-\eta_n}$,
     \columnbreak
    \item \label{eq:estim-3} $q_nA_nx_{\max,n} \leq \dfrac{\eta_n^3}{1-\eta_n}+\eta_n$,
    \item \label{eq:estim-4} $\sigma_{4,n} \leq x_{\max,n}\sigma_{3,n} \leq \dfrac{\eta_n(1+\eta_n)}{A_n} (\sigma_{2,n})^4$,
\end{enumerate}
\end{multicols}
\end{lemma}

\begin{proof}
    The inequalities defining \(\fA_n^\circ(A_n,\eta_n)\) in~\eqref{eq:defn-fan} give
    \[(1-\eta_n)(\sigma_{2,n})^3 \le \sigma_{3,n} \le x_{\max,n}\sigma_{2,n} \leq \dfrac{\eta_n}{A_n}(\sigma_{2,n})^2,\]
which, after division by \((\sigma_{2,n})^2\) yields~\ref{eq:estim-1}. The estimate in~\ref{eq:estim-2} follows directly from the last inequality in~\eqref{eq:defn-fan} and~\ref{eq:estim-1}. Combining the last two inequalities in~\eqref{eq:defn-fan} with~\ref{eq:estim-1} proves~\ref{eq:estim-3} :
$$ q_nA_nx_{\max,n} \leq \left(A_n \eta_n + \dfrac{1}{\sigma_{2,n}}\right)A_n \dfrac{\eta_n \sigma_{2,n}}{A_n} = \eta_n^2 A_n  \sigma_{2,n} + \eta_n \leq \dfrac{\eta_n^3}{1-\eta_n}+\eta_n.$$
The first inequality in~\ref{eq:estim-4} is trivial, whereas the second one is a direct application of the first two inequalities in~\eqref{eq:defn-fan}. %
\end{proof}

\subsubsection{Analysis of the mean process} Consider the mean process $m_n$ of $\bar Z_n$ : $m_n(s):=\mathbb E \bar Z_n(s)$, for all $s \geq 0$. It is easy to see that
$$ \mathbb EZ_n(s) = -s + \sum_{i=1}^{N_n} x_{i,n}\mathbb P\left(\xi_{i,n} \leq q_ns\right) = -s + \sum_{i=1}^{N_n} x_{i,n}\left(1-\exp\left( -q_nx_{i,n}s\right) \right).$$
Therefore,
$$ m_n(s) = \dfrac{-A_ns + \sum_{i=1}^{N_n} x_{i,n}\left(1-\exp\left( -q_nA_nx_{i,n}s\right) \right)}{\sigma_{2,n}A_n^2}.$$
From~\Cref{lem:bounds-on-parameters}\ref{eq:estim-3}, we have $q_nA_nx_{\max,n} \to 0$ and hence for any $s \in [0,T]$, by Taylor expansion,
\begin{align}
    m_n(s) &= \dfrac{1}{\sigma_{2,n}A_n^2} \left[-A_ns + q_nA_n\sigma_{2,n}s - \frac12q_n^2A_n^2\sigma_{3,n}s^2 + q_n^3A_n^3\sigma_{4,n}s^3 O_T(1)  \right] \nonumber \\
    & = \left(\dfrac{q_n\sigma_{2,n}-1}{A_n\sigma_{2,n}}\right)s  - \dfrac{1}{2} q_n^2\dfrac{\sigma_{3,n}}{\sigma_{2,n}}s^2 + q_n^3A_n\dfrac{\sigma_{4,n}}{\sigma_{2,n}}s^3O_T(1), \label{eq:mean-process-1}
\end{align}
where $O_T(1)$ denotes a term which is uniformly bounded in $n$ and $s$, the bound depending only on $T$. Observe that, by~\Cref{lem:bounds-on-parameters}~\ref{eq:estim-2}, we have $q_n\sigma_{2,n}\to 1$; hence using the last inequality in~\eqref{eq:defn-fan} and~\Cref{lem:bounds-on-parameters}~\ref{eq:estim-4} we get
$$  \Big \rvert \dfrac{q_n\sigma_{2,n}-1}{A_n\sigma_{2,n}}\Big \rvert \leq \eta_n =o(1), \; q_n^3A_n\dfrac{\sigma_{4,n}}{\sigma_{2,n}} \leq \eta_n(1+\eta_n) (q_n\sigma_{2,n})^3 =o(1),$$
whereas the first inequality in~\eqref{eq:defn-fan} yields
$$ q_n^2 \dfrac{\sigma_{3,n}}{\sigma_{2,n}} = (q_n\sigma_{2,n})^2 \dfrac{\sigma_{3,n}}{(\sigma_{2,n})^3} \to 1, \text{ as } n \to \infty.$$
Plugging-in these estimates in~\eqref{eq:mean-process-1}, we conclude
\begin{equation}{\label{eq:mean-process-2}}
    \sup_{s \in [0,T]} \Big \rvert m_n(s) -m(s)\Big \rvert \to 0, \text{ as } n \to \infty, \; m(s)=-\dfrac{s^2}{2}, \; s \in [0,T].
\end{equation}

\begingroup

\subsubsection{Proof of Theorem \ref{thm:ldp-Z}}
We use the variational representation for Poisson random measures of
 \cite[Theorem~2.1]{BudhirajaDupuisMaroulas2011}.
For a right-continuous step function $S$ on $[0,T]$ with finitely many jumps,
write $\widehat S$ for its continuous interpolation, namely, setting $\tau_0=0$ and letting
$\tau_1<\cdots<\tau_m$ be the jump times in $(0,T]$, $\widehat S$ agrees
with $S$ at $\tau_0,\ldots,\tau_m$, is affine on each $[\tau_{k-1},\tau_k]$,
and is constant on $[\tau_m,T]$.

\begin{lemma}\label{lem:weighted_exp_clock_mdp}
Let $v_n\to\infty$, and let $a_{ni},r_{ni}>0$, $1\leq i\leq N_n$, satisfy
\[
  \delta_n:=v_n\max_i a_{ni}\to0,\qquad
  r_n^*:=\max_i r_{ni}\to0,\qquad
  V_n:=v_n\sum_i a_{ni}^2r_{ni}\to1.
\]
Let $\xi_{ni}$ be independent exponential random variables of rates $r_{ni}$.
Set $S_n(t)=\sum_i a_{ni}\mathbf{1}_{\{\xi_{ni}\le t\}}$ and
$W_n(t)=\widehat S_n(t)-\mathbb E[S_n(t)]$, $0\le t\le T$.
Then $(W_n)$ satisfies an LDP on $\mathbb C([0,T])$ with the uniform
topology, speed $v_n$ and good rate function
\[
  I(h)=\begin{cases}
  \displaystyle\frac12\int_0^T\dot h(s)^2\,ds,
     & h(0)=0,\ h\in \mathcal{AC}([0,T]),\ \dot h\in L^2([0,T]),\\
  +\infty, & \text{otherwise}.
  \end{cases}
\]
\end{lemma}

\begin{proof}
In the proof, suppress $n$ on the individual coefficients, and write
$a_n^*=\max_i a_{ni}$. Let $\overline N_i$ be independent PRMs on
$[0,T]\times[0,\infty)$ with intensities $r_i\,ds\,dz$.
Let $\varphi=(\varphi_i)$ be nonnegative processes predictable with respect to the
usual augmentation of the joint natural filtration of $(\overline N_i)_i$, and assume
\[
  \mathbb E\!\left[\sum_i r_i\int_0^T \ell(\varphi_i(s))\,ds\right]<\infty,
  \qquad \ell(u)=u\log u-u+1,\quad u>0,\quad \ell(0)=1.
\]
We will refer to $\varphi=(\varphi_i)$ as a {\em control}. Set
\[
  N_i^\varphi(t)=\int_{[0,t]\times[0,\infty)}
       \mathbf{1}_{\{z\leq\varphi_i(s)\}}\,\overline N_i(ds\,dz),
  \qquad D_i^\varphi(t)=\mathbf{1}_{\{N_i^\varphi(t)\geq1\}}.
\]
Set $p_i(t)=1-e^{-r_it}$, $S_n^\varphi(t)=\sum_i a_iD_i^\varphi(t)$, and
$W_n^\varphi(t)=\widehat{S_n^\varphi}(t)-\sum_i a_ip_i(t)$.
Note that
$\|\widehat{S_n^\varphi}-S_n^\varphi\|_{\infty,T}\le a_n^*$ almost surely.
Clearly $W_n^1$ has the law of $W_n$. Set
\[
  J_n(\varphi)=\frac1{v_n}\sum_i r_i\int_0^T\ell(\varphi_i(s))\,ds.
\]
For $F\in C_b(\mathbb C([0,T]))$, the PRM variational representation
of~\cite[Theorem~2.1]{BudhirajaDupuisMaroulas2011}
(see also~\cite[Theorem~8.12]{BudhirajaDupuis2019}) gives
\begin{equation}\label{eq:clock_mdp_representation}
  L_n(F):=-\frac1{v_n}\log\mathbb E e^{-v_nF(W_n)}
  =\inf_\varphi\mathbb E\bigl[J_n(\varphi)+F(W_n^\varphi)\bigr].
\end{equation}

For a sequence of controls $\varphi^n=(\varphi_i^n)$ with $\sup_n\mathbb E J_n(\varphi^n)<\infty$, define, for a Borel set $B$ in $[0,T]$,
\[
  Q_n(B)=\int_B\sum_i a_ir_i|\varphi_i^n(s)-1|\,ds,\qquad
  U_n(t)=\int_0^t\sum_i a_ir_i(1-D_i^{\varphi^n}(s-))
                      (\varphi_i^n(s)-1)\,ds.
\]
The elementary entropy inequality
$z(y-1)\leq\ell(y)+e^z-1-z$, for $y\geq0$, $z\in\mathbb R$,
and $e^z-1-z\leq z^2e^{|z|}/2$ imply that, for $K>0$ and $B \subset [0,T]$,
\begin{equation}\label{eq:clock_mdp_control_bound}
  Q_n(B)\leq\frac{J_n(\varphi^n)}K
                 +\frac K2 e^{K\delta_n}V_n|B|.
\end{equation}
Indeed, apply the inequalities with
$z=Kv_na_i\operatorname{sgn}(\varphi_i^n-1)$, multiply by $r_i/v_n$,
and sum and integrate over $B$. In particular,
$\sup_n\mathbb E Q_n([0,T])<\infty$.

 Since $D_i^{\varphi^n}$ has intensity
$r_i(1-D_i^{\varphi^n}(s-))\varphi_i^n(s)$, we have
\[
  \sum_i a_i(D_i^{\varphi^n}(t)-p_i(t))=M_n(t)+U_n(t)-R_n(t),
  \qquad
  R_n(t)=\int_0^t\sum_i a_ir_i(D_i^{\varphi^n}(s)-p_i(s))\,ds,
\]
where $M_n$ is a martingale.
Doob's inequality
and \eqref{eq:clock_mdp_control_bound} give
\[
  \mathbb E\|M_n\|_\infty^2
  \leq4\sum_i a_i^2r_i\mathbb E\int_0^T\varphi_i^n(s)\,ds
  \leq4\left(\frac{TV_n}{v_n}+a_n^*\mathbb E Q_n([0,T])\right)
  \to0.
\]
Also, an elementary coupling argument gives
\[
  \mathbb E\sum_i a_i\sup_{t\leq T}|D_i^{\varphi^n}(t)-D_i^1(t)|
  \leq\mathbb E Q_n([0,T]).
\]
Furthermore, by independence and since $p_i(s)\leq Tr_i$, for $s \in [0,T]$,
\[
  \mathbb E\left|\sum_i a_ir_i(D_i^1(s)-p_i(s))\right|^2
  \leq T(r_n^*)^2\sum_i a_i^2r_i
  =\frac{TV_n(r_n^*)^2}{v_n}.
\]
Consequently,
\[
  \mathbb E\|R_n\|_\infty
  \leq Tr_n^*\left(\mathbb E Q_n([0,T])+\sqrt{TV_n/v_n}\right)
  \to0.
\]
Since $\|W_n^{\varphi^n}-U_n\|_{\infty,T}
\le a_n^*+\|M_n\|_{\infty,T}+\|R_n\|_{\infty,T}$, we now have from the above calculations that
\begin{equation}\label{eq:clock_mdp_controlled_limit}
  \|W_n^{\varphi^n}-U_n\|_\infty\stackrel{\mathbb P}{\to}0.
\end{equation}

We now show that $\lim_n L_n(F)=\inf_h\{I(h)+F(h)\}$,
where the infimum is over $h\in\mathbb C([0,T])$. For the lower bound,
fix $\varepsilon>0$ and, for each $n$, choose an admissible control $\varphi^n$
in \eqref{eq:clock_mdp_representation} such that
$\mathbb E[J_n(\varphi^n)+F(W_n^{\varphi^n})]\le L_n(F)+\varepsilon$.
Then $\mathbb E J_n(\varphi^n)\le 2\|F\|_\infty+\varepsilon$.
By \eqref{eq:clock_mdp_control_bound}, for $s<t$ and $K\ge 1$,
\[
  |U_n(t)-U_n(s)|\leq J_n(\varphi^n)/K
                   +(K/2)e^{K\delta_n}V_n(t-s).
\]
This shows that $(U_n)$ is tight in $\mathbb C([0,T])$. Thus by a standard subsequential argument we may assume that $(U_n,J_n(\varphi^n))\Rightarrow(U,J)$.
For any step function $g$ on $[0,T]$, the inequality used to prove \eqref{eq:clock_mdp_control_bound}, now with
$z=v_na_i(1-D_i^{\varphi^n}(s-))g(s)$, yields
\[
  \int_0^T g(s)\,dU_n(s)
  \leq J_n(\varphi^n)+\frac{V_n}{2}e^{\delta_n\|g\|_\infty}
                                 \int_0^T g(s)^2\,ds.
\]
Passing to the limit, and recalling that $g$ is a step function, we obtain
\[
  \int_0^T g(s)\,dU(s)\leq J+\frac12\int_0^T g(s)^2\,ds,
\]
where the left side denotes the corresponding sum of increments of $U$.
By a standard separability argument and the Riesz representation theorem,
$U$ is almost surely absolutely continuous, with
$U(t)=\int_0^t u(s)\,ds$ for some $u\in L^2([0,T])$, and $I(U)\leq J$.
Hence
\eqref{eq:clock_mdp_controlled_limit} and Fatou's lemma give
\[
  \liminf_n L_n(F)+\varepsilon\geq\mathbb E[J+F(U)]\geq\inf_h\{I(h)+F(h)\}.
\]

Letting $\varepsilon\downarrow0$ proves the lower bound.

For the reverse inequality, fix a bounded measurable $u$ on $[0,T]$ and
choose the deterministic controls $\varphi^n=(\varphi_i^n)$ with $\varphi_i^n(s)=1+v_na_i u(s)$, which, from our assumption on $\delta_n$,
are in $[1/2,2]$ for all large $n$. Taylor expansion of $\ell$ about one,
using $\delta_n\to0$ and $V_n\to1$, gives
\[
  J_n(\varphi^n)=\frac{V_n}{2}\int_0^T u(s)^2\,ds
                 +O\left(\delta_n V_n\int_0^T |u(s)|^3\,ds\right)
        \to\frac12\int_0^T u(s)^2\,ds.
\]
For the controls $\varphi^n$, $U_n(t)=\int_0^t u(s)v_n\sum_i
 a_i^2r_i(1-D_i^{\varphi^n}(s-))\,ds$. Since
$\mathbb E D_i^{\varphi^n}(s)\leq 2Tr_i$, we have
\[
  \mathbb E\left\|U_n-V_n\int_0^{\cdot}u(s)\,ds\right\|_\infty
  \leq2Tr_n^* V_n\|u\|_{L^1}\to0.
\]
Since these controls satisfy $\sup_n\mathbb E J_n(\varphi^n)<\infty$,
\eqref{eq:clock_mdp_controlled_limit} applies to this sequence as well;
together with the preceding estimate and $V_n\to1$, it gives
$W_n^{\varphi^n}\to h_u:=\int_0^{\cdot}u(s)\,ds$ in probability
in the uniform norm. Substituting these controls into \eqref{eq:clock_mdp_representation}
and using density of bounded functions in $L^2([0,T])$ yields
\[
  \limsup_n L_n(F)\leq\inf_{u\in L^2([0,T])}
         \left\{\frac12\int_0^T u(s)^2\,ds+F(h_u)\right\}
  =\inf_h\{I(h)+F(h)\}.
\]
Thus we have shown that the Laplace principle holds, namely, $\lim_n L_n(F)=\inf_h\{I(h)+F(h)\}$ for every $F\in C_b(\mathbb C([0,T]))$.
It is easily checked that $I$ has compact level sets, and therefore the Laplace
principle just proved implies the asserted LDP, cf.~\cite[Theorem~1.8]{BudhirajaDupuis2019}.
\end{proof}

\begin{proof}[Proof of \Cref{thm:ldp-Z}]
Apply Lemma~\ref{lem:weighted_exp_clock_mdp} with
\[
  v_n=A_n^3,\qquad a_{ni}=\frac{x_{i,n}}{\sigma_{2,n}A_n^2},\qquad
  r_{ni}=q_n A_n x_{i,n},\qquad \xi_{ni}=\frac{\xi_{i,n}}{q_n A_n}.
\]
By \eqref{eq:defn-fan} and Lemma~\ref{lem:bounds-on-parameters},
\[
  \delta_n=\frac{A_nx_{\max,n}}{\sigma_{2,n}}\to0,\qquad
  r_n^*=q_n A_n x_{\max,n}\to0,\qquad
  V_n=\frac{q_n\sigma_{3,n}}{\sigma_{2,n}^2}\to1.
\]
With $\widehat Z_n=\bar Z_n-S_n+\widehat S_n$,
we have $W_n=\widehat Z_n-m_n$ and
$\|\widehat Z_n-\bar Z_n\|_{\infty,T}\leq\max_i a_{ni}$ almost surely.
By \eqref{eq:mean-process-2}, $m_n\to m$, where $m(s)=-s^2/2$, uniformly on $[0,T]$.
The asserted LDP for $\widehat Z_n$ on $\mathbb C([0,T])$ is now immediate.
Using the interpolation bound above we now also have the LDP for $\bar Z_n$ in $\mathbb{D}[0,T]$ with rate $I_T$ (cf. \cite[Theorems~4.2.1 and~4.2.13]{DemboZeitouni2010}).
Since $I_T$ is finite only on continuous paths, the final statement in the theorem
follows from the fact that Skorokhod convergence to a continuous path implies
uniform convergence.
\end{proof}
\endgroup

\subsection{Uniform moderate deviation for the largest component}
\label{subsec:mod-dev-component}
In this subsection, we shall complete the proof of the uniform moderate deviation result in~\Cref{thm:weighted-moderate-deviation} from the LDP for the exploration process in~\Cref{thm:ldp-Z}. {To establish~\eqref{eq:weighted-uniform-md}, it suffices to prove
 the corresponding limit for an arbitrary sequence of triples in
 the envelope classes $\fA_n(K_{\mathrm{ent}},A_n,\eta_n)$.
 The uniform conclusion then follows by a standard subsequence argument.
 Specifically, fix sequences $A_n\to\infty$, $\eta_n\to0$, a constant
 $K_{\mathrm{ent}}\in(0,\infty)$, and an arbitrary sequence of triples
 $\left\{(N_n,\mathbf{x}_n,q_n)\in\fA_n(K_{\mathrm{ent}},A_n,\eta_n):n\geq1\right\}$.
 We shall show that}
\begin{equation}{\label{eq:seq-weighted-mdp}}
    \lim_{n \to \infty} \dfrac1{A_n^3} \log \mathbb P\left( |\mathcal{C}_{\max}\left(\mathscr{W}(\mathbf{x}_n,q_n)\right)| \geq A_n \right) = -\dfrac18.
\end{equation}
Towards that, let  $\mathcal{R} : \mathbb D_0([0,\infty)) \to \mathbb D_0([0,\infty))$ be the reflection map at $0$ :
$$ \mathcal{R} f(s) := f(s) - \inf_{0 \leq u \leq s} f(u), \; \forall \; s \geq 0.$$
Note that $\mathcal{R}$ is $2-$Lipschitz with respect to the uniform norm on $\mathbb D([0,T])$, i.e., $\|\mathcal{R}f-\mathcal{R}g\|_{\infty,T} \leq 2\|f-g\|_{\infty,T}$ for any $f,g \in \mathbb D([0,\infty))$ and $\mathcal{R} f=f$ provided $f$ is non-negative valued. The connection between~\eqref{eq:seq-weighted-mdp} and~\Cref{thm:ldp-Z} is given by the following statement, which is immediate from~\Cref{cor:simul-breadtg-first} :
\begin{equation*}
     \mathbb P\left( |\mathcal{C}_{\max}\left(\mathscr{W}(\mathbf{x}_n,q_n)\right)| \geq A_n \right) = \mathbb P \left( \mathcal{R}\bar Z_n \text{ has an excursion above $0$ of length at least 1} \right).
\end{equation*}

\subsubsection{Variational lower bound} We proceed to prove the lower bound in~\eqref{eq:seq-weighted-mdp}, that is
\begin{equation}{\label{eq:seq-weighted-mdp-lower}}
    \liminf_{n \to \infty} \dfrac1{A_n^3} \log \mathbb P\left( |\mathcal{C}_{\max}\left(\mathscr{W}(\mathbf{x}_n,q_n)\right)| \geq A_n \right) \geq -\dfrac18.
\end{equation}
Fix $f \in \mathbb C_0([0,\infty))$ such that $\mathcal{R}f$ has an excursion $[a,b]$ above $0$ with $b-a>1$. Let $T \in (b, \infty)$ and $\varepsilon >0$ be such that $b-a-2\varepsilon>1$. Since $\mathcal{R}f$ is continuous and strictly positive on $(a,b)$, we have $\gamma := \inf_{a+\varepsilon \leq x \leq b-\varepsilon} \mathcal{R}f(x) >0.$ Consider $\mathcal{B}_{\infty,T}(f,\gamma/4)$ defined as
$$ \mathcal{B}_{\infty,T}(f,\gamma/4) := \left\{ g \in \mathbb D_0([0,\infty)) \; : \; \|f-g\|_{\infty, T} < \gamma/4\right\},$$
 the open ball of radius $\gamma/4$ in $\mathbb D_0([0,\infty))$ with respect to the uniform distance over $[0,T]$. For any $g \in \mathcal{B}_{\infty,T}(f,\gamma/4)$, we have $\|\mathcal{R}g-\mathcal{R}f\|_{\infty,T} \leq 2\|f-g\|_{\infty,T} < \gamma/2$ and, therefore, $\mathcal{R}g(x) > \mathcal{R}f(x) - \gamma/2 \geq \gamma/2$, for any $x \in [a+\varepsilon, b-\varepsilon]$. In particular, $\mathcal{R}g$ must have an excursion segment with length greater than $1$. This shows that
$$ \mathcal{B}_{\infty,T}(f,\gamma/4) \subseteq \left\{ g \in \mathbb D_0([0,\infty))\, : \; \mathcal{R}g \text{ has an excursion segment of length greater than $1$}\right\}.$$
Note that $\bar Z_n(s) \to -\infty$ as $s \to \infty$ and, therefore, $\mathcal{R}\bar Z_n$ becomes zero eventually. ~\Cref{lem:excursion} guarantees that any excursion segment of $\mathcal{R} \bar Z_n$ is contained in an excursion above $0$ and, hence, applying~\Cref{thm:ldp-Z} we get
\begin{align*}
    \liminf_{n \to \infty} \dfrac1{A_n^3} \log \mathbb P\left( |\mathcal{C}_{\max}\left(\mathscr{W}(\mathbf{x}_n,q_n)\right)| \geq A_n \right) & \geq \liminf_{n \to \infty} \dfrac1{A_n^3} \log \mathbb P \left( \bar Z_n \in \mathcal{B}_{\infty,T}(f,\gamma/4) \right) \\
    & \geq - \inf_{g \in \mathcal{B}_{\infty,T}(f,\gamma/4)} I_T(g) \geq - I_T(f).
\end{align*}
All that remains is to optimize $I_T(f)$ over $f$ such that $\mathcal{R}f$ has an excursion of length greater than $1$. Fix $\delta >0$ and define $f_{\delta} \in \mathbb C_0([0,\infty))$ as follows :

\begin{minipage}{0.48\textwidth}
    \begin{equation*}
        \dot{f}_{\delta}(x) = \begin{cases}
            \dfrac{1+\delta}{2} -x, & 0 \leq x \leq 1+\delta,\\
            -x, & x>1+\delta,
        \end{cases}
    \end{equation*}
\end{minipage}
\hfill %
\begin{minipage}{0.48\textwidth}
   \begin{equation*}
        f_{\delta}(x) = \begin{cases}
            \dfrac{1+\delta}{2}x -\dfrac{x^2}{2}, & 0 \leq x \leq 1+\delta,\\
            \dfrac{(1+\delta)^2}{2}-\dfrac{x^2}{2}, & x>1+\delta.
        \end{cases}
    \end{equation*}
\end{minipage}
Clearly, $f_{\delta}(0)=f_{\delta}(1+\delta)=0$, $f_{\delta}$ is strictly positive on $(0,1+\delta)$; therefore $\mathcal{R}f_{\delta}$ has the excursion $[0,1+\delta]$ over $0$ of length greater than $1$. On the other hand, for any $T >1+\delta$,
$$ I_T\left(f_{\delta} \right) = \dfrac{1}{2} \int_0^{1+\delta} \left(\dfrac{1+\delta}{2}\right)^2dx = \dfrac{(1+\delta)^3}{8}.$$
Therefore,
$$  \liminf_{n \to \infty} \dfrac1{A_n^3} \log \mathbb P\left( |\mathcal{C}_{\max}\left(\mathscr{W}(\mathbf{x}_n,q_n)\right)| \geq A_n \right) \geq - \dfrac{(1+\delta)^3}{8}, \; \forall \; \delta >0.$$
Taking $\delta \downarrow 0$ proves~\eqref{eq:seq-weighted-mdp-lower}.

\begin{remark}
    The choice of $f_{\delta}$ above can be heuristically argued as follows. Without the constraint of having excursions of length greater than $1$, the \emph{Euler--Lagrange} equation for optimizing $I_T(f)$ is $\ddot{f} \equiv -1$. Therefore, our choice of $f$ should be close to the function $g$ which (if exists) has an excursion $[0,1]$, in particular $g(0)=g(1)=0$, and satisfies the \emph{Euler--Lagrange} equation $\ddot{g} \equiv -1$.  The unique solution to this is given by $g(x)=x(1-x)/2$. $f_{\delta}$ is just an approximation of $g$ so that the excursion has length strictly larger than $1$.
\end{remark}

\begin{remark}{\label{eq:rem:lower-without-entropy}}
    The proof of~\eqref{eq:seq-weighted-mdp-lower} given above does not use any assumption on $N_n$. Indeed, the lower bound in~\eqref{eq:seq-weighted-mdp-lower} is valid for any arbitrary sequence of triples $\left\{(N_n,\mathbf{x}_n, q_n) \in \fA^\circ_n(A_n, \eta_n): n \geq 1 \right\}$.
\end{remark}

\subsubsection{Variational upper bound on finite horizon} We now prove the matching upper bound in~\eqref{eq:seq-weighted-mdp}, that is
\begin{equation}{\label{eq:seq-weighted-mdp-upper}}
    \limsup_{n \to \infty} \dfrac1{A_n^3} \log \mathbb P\left( |\mathcal{C}_{\max}\left(\mathscr{W}(\mathbf{x}_n,q_n)\right)| \geq A_n \right) \leq -\dfrac18.
\end{equation}
We need to decompose the event of $\mathcal{R}\bar Z_n$ having an excursion above $0$ of length at least $1$ into two sub-events: One concerning an early excursion where the excursion happens before a fixed time and another event to allow for the excursion to happen very late. This is required to compensate for the fact that the LDP in~\Cref{thm:ldp-Z} is only on compact time intervals $[0,T]$. With this idea in mind, we fix $T \in (0,\infty)$ and define the events $\mathcal{E}^{\mathrm{early}}_{n,T}$ and $\mathcal{E}^{\mathrm{late}}_{n,T}$ to be the events that $\mathcal{R}\bar Z_n$ has an excursion above $0$ of length at least $1$ with its left endpoints on/before and after $T$, respectively; therefore
\begin{equation}{\label{eq:upper-decomp}}
   \mathbb P\left( |\mathcal{C}_{\max}\left(\mathscr{W}(\mathbf{x}_n,q_n)\right)| \geq A_n \right) \leq \mathbb P\left( \mathcal{E}^{\mathrm{early}}_{n,T}\right) + \mathbb P\left( \mathcal{E}^{\mathrm{late}}_{n,T}\right).
\end{equation}
Suppose $\mathcal{R}\bar Z_n$ has an excursion $[a,b]$ above $0$ with $b-a \geq 1$ and $a \leq T.$ Note that any excursion of $\mathcal{R}\bar Z_n$ above $0$, or equivalently any excursion of $\bar Z_n$ above its past minima, starts at one of the jump points $\xi_{i,n}/(q_nA_n)$ for some $i \in [N_n]$. If $a=\xi_{i,n}/(q_nA_n) \geq 0$, then $\bar Z_n(a-)+ x_{i,n}/(\sigma_{2,n}A_n^2) = \bar Z_n(a)$ and thus for any $x \in (a,b),$
\begin{align*}
  \bar Z_n(x) > \bar Z_n(a-) = \bar Z_n(a) -  \dfrac{x_{i,n}}{\sigma_{2,n}A_n^2} \geq \bar Z_n(a) - \dfrac{x_{\max,n}}{\sigma_{2,n}A_n^2}.
\end{align*}
Fix any $\delta \in (0,1/4)$. Since $x_{\max,n}/(\sigma_{2,n}A_n^2)=o(1)$ from~\eqref{eq:defn-fan}, we can conclude that for large enough $n$,
$$ \mathcal{E}^{\mathrm{early}}_{n,T} \subseteq \left( \sup_{0 \leq a \leq T} \left(\bar Z_n(a+1-\delta) - \bar Z_n(a)\right) \geq -\delta \right).$$
Note that the set
$$\mathbb F_{T, \delta} := \left\{ f \in \mathbb D_0([0,T+1]): \sup_{0 \leq a \leq T} (f(a+1-\delta)-f(a)) \geq - \delta\right\}$$
is closed in $\mathbb D_0([0,T+1])$ with respect to the uniform norm; therefore~\Cref{thm:ldp-Z} yields that
\begin{equation}{\label{eq:early-es1}}
    \limsup_{n \to \infty} \dfrac1{A_n^3} \log \mathbb P\left( \mathcal{E}^{\mathrm{early}}_{n,T}\right) \leq -\inf \left\{ I_{T+1}(f) : f \in \mathbb F_{T,\delta}\right\}.
\end{equation}
 If \(f\in \mathbb F_{T,\delta}\) and \(I_{T+1}(f)<\infty\), then for some \(a\in[0,T]\),
\begin{align*}
  \int_a^{a+1-\delta}\bigl(\dot f(t)+t\bigr)\dd t
  =f(a+1-\delta)-f(a)+\int_a^{a+1-\delta}t\dd t &\ge -\delta+\dfrac{(2a+1-\delta)(1-\delta)}{2} \\
  &\geq -\delta + \dfrac{(1-\delta)^2}{2} \geq \frac12-2\delta >0.
\end{align*}
Consequently, Cauchy--Schwarz inequality gives
\begin{equation*}
  I_{T+1}(f)
  \ge\frac12\int_a^{a+1-\delta}\bigl(\dot f(t)+t\bigr)^2\dd t
  \ge \dfrac{1}{2(1-\delta)} \left(\frac12-2\delta\right)^2.
  \label{eq:weighted-compact-energy}
\end{equation*}
Plugging-in this estimate in~\eqref{eq:early-es1} and taking $\delta \downarrow 0$, we conclude that
\begin{equation}{\label{eq:early-es2}}
    \limsup_{n \to \infty} \dfrac1{A_n^3} \log \mathbb P\left( \mathcal{E}^{\mathrm{early}}_{n,T}\right) \leq -\frac18.
\end{equation}

\subsubsection{Late start excursion}

We now turn our attention to the event \(\mathcal{E}_{n,T}^{\mathrm{late}}\), that is \(\mathcal{R} \bar Z_n\) has an excursion above $0$
of length at least \(1\) whose left endpoint is greater than \(T\).
Suppose an excursion begins with the jump at \(\tau_{i,n}:=\xi_{i,n}/(q_nA_n)>T \) and lasts for at least one unit of time.  Since \(\bar Z_n\) has slope \(-1/(\sigma_{2,n}A_n)\) between jumps, its jump mass on
\([\tau_{i,n},\tau_{i,n}+1)\), including the initial jump, must be at least \(1/(\sigma_{2,n}A_n)\). After an algebraic simplification, this condition is equivalent to
\begin{equation*}
  u_{i,n}+\sum_{j\ne i}u_{j,n}
    \mathbbm{1}_{(\tau_{i,n}<\tau_{j,n} < \tau_{i,n}+1)}\ge \dfrac{A_n^2}{\sigma_{2,n}},
\end{equation*}
{where $u_{j,n}:=x_{j,n}A_n/\sigma_{2,n}$.}
In other words,
\begin{equation}
 \mathcal{E}_{n,T}^{\mathrm{late}} \subseteq  \bigcup_{i \in [N_n]} \left(\tau_{i,n} > T \text{ and } u_{i,n} + \sum_{j\ne i}u_{j,n}
    \mathbbm{1}_{(\tau_{i,n}<\tau_{j,n} < \tau_{i,n}+1)}\ge  \dfrac{A_n^2}{\sigma_{2,n}} \right).
  \label{eq:weighted-late-mass}
\end{equation}
{From independence of exponential clocks, for any $i \in [N_n]$, $j \neq i$, and  $t \in (T, \infty)$,}
\begin{align*}
     \mathbb P(\tau_{i,n}<\tau_{j,n} < \tau_{i,n}+1 \mid \tau_{i,n}=t)
  &=e^{-x_{j,n}q_nA_nt}(1-e^{-q_nA_nx_{j,n}}) \\
  & \leq e^{-x_{j,n}q_nA_nT}(1-e^{-q_nA_nx_{j,n}}) =:p_{j,n}^{(T)}, \; \forall \; t >T.
\end{align*}
For $j \in [N_n]$, let \(B_{j,n}^{(T)}\) be independent Bernoulli variables with parameters
\(p_{j,n}^{(T)}\).  A union bound over $i$ in~\eqref{eq:weighted-late-mass} then yields
\begin{align}
  \mathbb P\left( \mathcal{E}_{n,T}^{\mathrm{late}}\right)
  &\le\sum_{i=1}^{N_n}\mathbb E \left[
    \mathbbm{1}_{(\tau_{i,n}>T)}
    \mathbb P\!\left(
      u_{i,n}+\sum_{j\ne i}u_{j,n}
        \mathbbm{1}_{(\tau_{i,n}<\tau_{j,n} < \tau_{i,n}+1)}\ge  \dfrac{A_n^2}{\sigma_{2,n}}
      \,\middle|\,\tau_{i,n}
    \right)
  \right]\notag\\
  &\le N_n\max_{1\le i\le N_n}
    \exp\left(-x_{i,n}q_nA_nT\right)\mathbb P \left(
      u_{i,n}+\sum_{j\ne i}u_{j,n}B_{j,n}^{(T)}\ge  \dfrac{A_n^2}{\sigma_{2,n}}
    \right) \notag \\
    & \le N_n\max_{1\le i\le N_n}
   \mathbb P \left(
      \sum_{j\ne i}u_{j,n}B_{j,n}^{(T)}\ge  \dfrac{A_n^2}{\sigma_{2,n}} - u_{i,n}
    \right).
  \label{eq:weighted-late-root-union}
\end{align}
We will now employ Chernoff's bound to give an upper bound to the probability in the RHS of~\eqref{eq:weighted-late-root-union}. Towards that goal, we start with estimating the exponential moments for the Bernoulli sum.
\begin{equation*}
    \log \mathbb E \exp \left( \sum_{j\ne i}u_{j,n}B_{j,n}^{(T)}\right)  \leq  \log \mathbb E \exp \left( \sum_{j=1}^{N_n} u_{j,n}B_{j,n}^{(T)}\right) = \sum_{j=1}^{N_n} \log \left[ 1+(e^{u_{j,n}}-1)p_{j,n}^{(T)}\right].
\end{equation*}
Recall that $\max_{1\le i \le N_n} u_{i,n} = A_nx_{\max,n}/\sigma_{2,n} \leq \eta_n =o(1)$ and by~\Cref{lem:bounds-on-parameters}\ref{eq:estim-3} we also have $\max_{1\le j \le N_n} q_nA_nx_{j,n} = q_nA_nx_{\max,n}=o(1)$. These yield the following Taylor expansions, where, like earlier, $O_{T}(1)$ refers to (several) quantities which are uniformly bounded in $n$ and $i$, but may depend on the choice of $T$.
$$ p_{j,n}^{(T)} = q_nA_nx_{j,n} - \left(T+\frac12\right) q_n^2A_n^2x_{j,n}^2 + q_n^3A_n^3x_{j,n}^3O_T(1)$$
and
\begin{align*}
     \log \left[ 1+(e^{u_{j,n}}-1)p_{j,n}^{(T)}\right]
    &= \left(e^{u_{j,n}}-1\right)p_{j,n}^{(T)} - \dfrac{1}{2}\left(\left(e^{u_{j,n}}-1\right)p_{j,n}^{(T)}\right)^2  + \big \rvert e^{u_{j,n}}-1\big \rvert ^3p_{j,n}^{(T)}O_{T}(1) \nonumber \\
    &=  u_{j,n}p_{j,n}^{(T)} + \frac12 u_{j,n}^2p_{j,n}^{(T)}(1-p_{j,n}^{(T)}) + u_{j,n}^3p_{j,n}^{(T)}O_T(1) \nonumber \\
    & \leq u_{j,n}p_{j,n}^{(T)} + \frac12 u_{j,n}^2x_{j,n}q_nA_n + u_{j,n}^3x_{j,n}q_nA_nO_T(1), \notag
\end{align*}
where the last line follows from the observation that $p_{j,n}^{(T)} \leq q_nA_nx_{j,n}$. Combining these together and expanding $u_{j,n}$, we can write
\begin{align*}
   \log \left[ 1+(e^{u_{j,n}}-1)p_{j,n}^{(T)}\right] &\leq   \dfrac{x_{j,n}^2q_nA_n^2}{\sigma_{2,n}} - \left(T+\frac12\right) \dfrac{x_{j,n}^3q_n^2A_n^3}{\sigma_{2,n}} + \dfrac{x_{j,n}^4q_n^3A_n^4}{\sigma_{2,n}}O_T(1) \\
   & \qquad \qquad \qquad + \frac12 \dfrac{x_{j,n}^3q_nA_n^3}{(\sigma_{2,n})^2} +  \dfrac{x_{j,n}^4q_nA_n^4}{(\sigma_{2,n})^3}O_T(1).
\end{align*}
Summing over $j$, we get
\begin{align}
    \log \mathbb E \exp \left( \sum_{j\ne i}u_{j,n}B_{j,n}^{(T)}\right) & \leq  q_nA_n^2 - \left(T+\frac12\right) \dfrac{ \sigma_{3,n} q_n^2A_n^3}{\sigma_{2,n}} + \dfrac{\sigma_{4,n}q_n^3A_n^4}{\sigma_{2,n}}O_T(1)  \nonumber \\
   & \qquad \qquad \qquad + \dfrac{1}{2}\dfrac{\sigma_{3,n}q_nA_n^3}{(\sigma_{2,n})^2} +  \dfrac{\sigma_{4,n}q_nA_n^4}{(\sigma_{2,n})^3}O_T(1) \nonumber.
\end{align}
By~\Cref{lem:bounds-on-parameters}\ref{eq:estim-2} and~\ref{eq:estim-4}, the third and the fifth term in the RHS of the above display is $o(A_n^3)$, for fixed $T$, whereas the second term and the fourth term converges to $-(T+1/2)$ and $1/2$, respectively, upon dividing by $A_n^3$, as $n \to \infty$. \emph{Chernoff's bound}, therefore, yields the following for any fixed $T>0$:
\begin{align}
    \log \max_{1\le i\le N_n}
   \mathbb P \left(
      \sum_{j\ne i}u_{j,n}B_{j,n}^{(T)}\ge  \dfrac{A_n^2}{\sigma_{2,n}} - u_{i,n}
    \right) & \leq - \dfrac{A_n^2}{\sigma_{2,n}} + u_{i,n} + q_nA_n^2 -TA_n^3(1+o(1)) \notag \\
    & \leq A_n^2 \left(q_n - \dfrac{1}{\sigma_{2,n}} \right) + \eta_n - TA_n^3(1+o(1)) \notag \\
    & \leq A_n^3\eta_n  + \eta_n - TA_n^3(1+o(1)), \notag
\end{align}
where the last line follows from~\eqref{eq:defn-fan}. Recalling that $\log N_n \leq K_{\mathrm{ent}}A_n^3$, we conclude from~\eqref{eq:weighted-late-root-union} that
\begin{equation}{\label{eq:late-root-prob-es}}
    \limsup_{n \to \infty} \dfrac{1}{A_n^3} \log  \mathbb P\left( \mathcal{E}_{n,T}^{\mathrm{late}}\right) \leq K_{\mathrm{ent}} - T.
\end{equation}
Combining~\eqref{eq:early-es2} and~\eqref{eq:late-root-prob-es} by~\eqref{eq:upper-decomp}, we conclude the required moderate deviation upper bound in~\eqref{eq:seq-weighted-mdp-upper} after taking $T$ to be large enough.

\subsubsection{Proof of~\texorpdfstring{\Cref{thm:weighted-moderate-deviation}}{Theorem \getrefnumber{thm:weighted-moderate-deviation}}}
{The bounds above establish~\eqref{eq:seq-weighted-mdp} for every admissible
sequence, which, as discussed previously, proves~\eqref{eq:weighted-uniform-md}. The uniform
lower bound~\eqref{eq:weighted-uniform-lower} on the larger set
$\fA_n^\circ(A_n,\eta_n)$ follows by the same subsequence argument,
since~\Cref{eq:rem:lower-without-entropy} establishes the lower bound
for every sequence in this larger class.}

\section{Appendix}
\label{sec:appendix}

\begin{lemma}
\label{lem:deterministic-time-hazard}
Let $m \geq 1$ and \((\mathsf X_k)_{k=0}^m\) be a stationary, time-homogeneous Markov chain
on the countable state space $\Omega$ with stationary law \(\pi\).
Let \(S,E \subseteq \Omega\) be measurable sets such that
\begin{equation*}
  \pi(S)\ge 1-\kappa
  \qquad \text{and} \qquad
  \inf_{x\in S}\mathbb P(\mathsf X_1 \in E \mid \mathsf X_0=x)\ge\delta,
\end{equation*}
for some $\kappa, \delta \in [0,1]$. Then
\begin{equation*}
  \mathbb P(\mathsf X_1\notin E,\ldots,\mathsf X_m\notin E)
  \le2\kappa+(1-\delta)^{m/2}.
\end{equation*}
\end{lemma}

\begingroup

\begin{proof}
Suppose $\delta<1$. For $0\leq k\leq m$, set
\[
  A_k:=\{\mathsf X_1\notin E,\ldots,\mathsf X_k\notin E\},
  \qquad N_k:=\sum_{j=0}^{k-1}\mathbbm{1}_{\{\mathsf X_j\in S\}},
\]
where $A_0$ is the whole sample space and $N_0=0$.
By the Markov property, $Y_k:=\mathbbm{1}_{A_k}(1-\delta)^{-N_k}$
is a nonnegative supermartingale with respect to the natural filtration,
with $Y_0=1$. Hence
\[
  \mathbb P(A_m)
  \leq\mathbb P(N_m<m/2)+(1-\delta)^{m/2}\mathbb E Y_m
  \leq2\kappa+(1-\delta)^{m/2},
\]
where stationarity and Markov's inequality bound the first term.
The case $\delta=1$ follows by applying the bound with $\delta'<1$
and letting $\delta'\uparrow1$.
\end{proof}
\endgroup

\begin{lemma}{\label{lem:excursion}}
Let $[a,b]$ be an excursion segment of  $g \in \mathbb D_0([0,\infty))$ with $g \geq 0$ and suppose
$\{s\ge b: \bar g(s)=0\}\neq\emptyset$, where $\bar g(s):= \min(g(s-),g(s))$, for all $s \geq 0$ and $g(0-):=0$. Then $[a,b]$ is contained in a unique excursion
$[\ell,r]$ of $g$ over $0$, where $\ell=\sup\{s\le a: \bar g (s)=0\}$ and
$r=\inf\{s\ge b: \bar g(s)=0\}$.
\end{lemma}

\begin{proof}
Note that the set $\mathcal Z:=\{s\ge0: \bar g(s)=0\}$ is closed. Indeed, if $s_k\uparrow s$ (resp.\
$s_k\downarrow s$) strictly with $\bar g(s_k)=0$, then $g(s-)=0$ (resp.\ $g(s)=0$) and thus $\bar g(s)=0$.
Therefore, by definition, $\ell,r\in\mathcal Z$, and $\mathcal Z\cap(\ell,r)=\emptyset$. This shows that $[\ell,r]$ is an excursion of $g$ over $0$. Uniqueness holds because distinct excursions
intersect in at most one point.
\end{proof}

\section*{Acknowledgments}
Shankar Bhamidi was partially supported by NSF grants DMS-2113662,
DMS-2413928, and DMS-2434559.  Amarjit Budhiraja was partially supported by
NSF grant DMS-2506010.  Shankar Bhamidi and Amarjit Budhiraja were partially
supported by NSF Research Training Group grant DMS-2134107.  Part of this work
was supported by NSF grant DMS-1928930 while Shankar Bhamidi was in residence
at the Simons Laufer Mathematical Sciences Institute in Berkeley, California,
during the Spring 2025 semester.

\section*{Declaration on the use of AI}
Codex from OpenAI was used to assist with \LaTeX{} formatting, preparation of the
manuscript for arXiv, proof checking, and the development of some proof ideas.
The authors take full responsibility for the mathematical content and correctness
of the paper.

\bibliographystyle{amsalpha}
\bibliography{references_arxiv}

@book{DemboZeitouni2010,
  author    = {Dembo, Amir and Zeitouni, Ofer},
  title     = {Large Deviations Techniques and Applications},
  edition   = {2},
  series    = {Stochastic Modelling and Applied Probability},
  volume    = {38},
  publisher = {Springer-Verlag, Berlin},
  year      = {2010},
  doi       = {10.1007/978-3-642-03311-7}
}

@article{LubetzkyPeled,
  author  = {Lubetzky, Eyal and Peled, Yuval},
  title   = {Noise Sensitivity of Critical Random Graphs},
  journal = {Israel Journal of Mathematics},
  volume  = {252},
  number  = {1},
  pages   = {187--214},
  year    = {2022},
  doi     = {10.1007/s11856-022-2354-y},
  eprint  = {2009.01707}
}

@article{RobertsStatic,
  author  = {Roberts, Matthew I.},
  title   = {The Probability of Unusually Large Components in the
             Near-Critical {Erd{\H{o}}s--R{\'e}nyi} Graph},
  journal = {Advances in Applied Probability},
  volume  = {50},
  number  = {1},
  pages   = {245--271},
  year    = {2018},
  doi     = {10.1017/apr.2018.12}
}

@article{RobertsSengul,
  author  = {Roberts, Matthew I. and {\c S}eng{\"u}l, Bat{\i}},
  title   = {Exceptional Times of the Critical Dynamical
             {Erd{\H{o}}s--R{\'e}nyi} Graph},
  journal = {Annals of Applied Probability},
  volume  = {28},
  number  = {4},
  pages   = {2275--2308},
  year    = {2018},
  doi     = {10.1214/17-AAP1357}
}

@article{Aldous,
  author  = {Aldous, David},
  title   = {Brownian Excursions, Critical Random Graphs and the
             Multiplicative Coalescent},
  journal = {Annals of Probability},
  volume  = {25},
  number  = {2},
  pages   = {812--854},
  year    = {1997},
  doi     = {10.1214/aop/1024404421}
}

@article{Limic,
  author  = {Limic, Vlada},
  title   = {The Eternal Multiplicative Coalescent Encoding via Excursions
             of {L{\'e}vy}-Type Processes},
  journal = {Bernoulli},
  volume  = {25},
  number  = {4A},
  pages   = {2479--2507},
  year    = {2019},
  doi     = {10.3150/18-BEJ1060}
}

@article{Rossignol,
  author  = {Rossignol, Rapha{\"e}l},
  title   = {Scaling Limit of Dynamical Percolation on Critical
             {Erd{\H{o}}s--R{\'e}nyi} Random Graphs},
  journal = {Annals of Probability},
  volume  = {49},
  number  = {1},
  pages   = {322--399},
  year    = {2021},
  doi     = {10.1214/20-AOP1472}
}

@article{BBBSW25,
  author  = {Baslingker, Jnaneshwar and Bhamidi, Shankar and Broutin, Nicolas
             and Sen, Sanchayan and Wang, Xuan},
  title   = {Scaling limits and universality: Critical percolation on weighted
             graphs converging to an {$L^3$} graphon},
  journal = {Transactions of the American Mathematical Society},
  volume  = {378},
  pages   = {3157--3228},
  year    = {2025},
  doi     = {10.1090/tran/9267}
}

@article{ErdosRenyi1959,
  author  = {Erd{\H{o}}s, P{\'a}l and R{\'e}nyi, Alfr{\'e}d},
  title   = {On Random Graphs {I}},
  journal = {Publicationes Mathematicae Debrecen},
  volume  = {6},
  number  = {3--4},
  pages   = {290--297},
  year    = {1959},
  doi     = {10.5486/PMD.1959.6.3-4.12}
}

@article{ErdosRenyi1960,
  author  = {Erd{\H{o}}s, P{\'a}l and R{\'e}nyi, Alfr{\'e}d},
  title   = {On the Evolution of Random Graphs},
  journal = {Publ. Math. Inst. Hung. Acad. Sci.},
  volume  = {5},
  pages   = {17--61},
  year    = {1960}
}

@article{Gilbert1959,
  author  = {Gilbert, E. N.},
  title   = {Random Graphs},
  journal = {The Annals of Mathematical Statistics},
  volume  = {30},
  number  = {4},
  pages   = {1141--1144},
  year    = {1959},
  doi     = {10.1214/aoms/1177706098}
}

@book{Bollobas2001,
  author    = {Bollob{\'a}s, B{\'e}la},
  title     = {Random Graphs},
  edition   = {2},
  series    = {Cambridge Studies in Advanced Mathematics},
  volume    = {73},
  publisher = {Cambridge University Press},
  year      = {2001}
}

@book{vdHofstad2017,
  author    = {van der Hofstad, Remco},
  title     = {Random Graphs and Complex Networks, Vol. 1},
  series    = {Cambridge Series in Statistical and Probabilistic Mathematics},
  volume    = {43},
  publisher = {Cambridge University Press},
  year      = {2017}
}

@article{Newman2003,
  author  = {Newman, M. E. J.},
  title   = {The Structure and Function of Complex Networks},
  journal = {SIAM Review},
  volume  = {45},
  number  = {2},
  pages   = {167--256},
  year    = {2003}
}

@article{AlbertBarabasi2002,
  author  = {Albert, R{\'e}ka and Barab{\'a}si, Albert-L{\'a}szl{\'o}},
  title   = {Statistical Mechanics of Complex Networks},
  journal = {Reviews of Modern Physics},
  volume  = {74},
  number  = {1},
  pages   = {47--97},
  year    = {2002}
}

@article{AldousLimic1998,
  author  = {Aldous, David and Limic, Vlada},
  title   = {The Entrance Boundary of the Multiplicative Coalescent},
  journal = {Electronic Journal of Probability},
  volume  = {3},
  number  = {3},
  pages   = {1--59},
  year    = {1998},
  doi     = {10.1214/EJP.v3-25}
}

@article{Pit01,
  author={Pittel, Boris}, 
  title={On the largest component of the random graph at a nearcritical stage},
  journal={J. Combin. Theory Ser. B}, 
  volume={82}, 
  number={2}, 
  pages={237--269}, 
  year={2001}
  }

@article{AKP21,
  author={Andreis, Luisa and K\"onig, Wolfgang and Patterson, Robert I. A.},
  title={A large-deviations principle for all the cluster sizes of a sparse {Erd{\H{o}}s--R{\'e}nyi} graph},
  journal={Random Structures Algorithms}, 
  volume={59}, 
  number={4}, 
  pages={522--553}, 
  year={2021}
  }

@article{AKLP23,
  author={Andreis, Luisa and K\"onig, Wolfgang and Langhammer, Heide and Patterson, Robert I. A.},
  title={A large-deviations principle for all the components in a sparse inhomogeneous random graph},
  journal={Probab. Theory Related Fields}, 
  volume={186}, 
  number={1-2}, 
  pages={521--620}, 
  year={2023}
  }

@article{vdHKvL18,
  author={van der Hofstad, Remco and Kliem, Sandra and van Leeuwaarden, Johan S. H.},
  title={Cluster tails for critical power-law inhomogeneous random graphs},
  journal={J. Stat. Phys.}, 
  volume={171},
  pages={38--95},
  year={2018}
  }

@article{Puh05,
  author={Puhalskii, Anatolii A.}, 
  title={Stochastic processes in random graphs},
  journal={Ann. Probab.}, 
  volume={33}, 
  number={1}, 
  pages={337--412}, 
  year={2005}
  }

@article{BBDW22,
  author={Bhamidi, Shankar and Budhiraja, Amarjit and Dupuis, Paul and Wu, Ruoyu},
  title={Rare event asymptotics for exploration processes for random graphs},
  journal={Ann. Appl. Probab.}, 
  volume={32}, 
  number={2}, 
  pages={1112--1178}, 
  year={2022}
  }

@article{HPS97,
  author={H\"aggstr\"om, Olle and Peres, Yuval and Steif, Jeffrey E.}, 
  title={Dynamical percolation},
  journal={Ann. Inst. H. Poincar\'e Probab. Statist.}, 
  volume={33}, 
  number={4}, 
  pages={497--528}, 
  year={1997}
  }

@book{BudhirajaDupuis2019,
  author    = {Budhiraja, Amarjit and Dupuis, Paul},
  title     = {Analysis and Approximation of Rare Events: Representations and Weak Convergence Methods},
  series    = {Probability Theory and Stochastic Modelling},
  volume    = {94},
  publisher = {Springer},
  year      = {2019},
  doi       = {10.1007/978-1-4939-9579-0}
}

@article{BudhirajaDupuisMaroulas2011,
  author  = {Budhiraja, Amarjit and Dupuis, Paul and Maroulas, Vasileios},
  title   = {Variational representations for continuous time processes},
  journal = {Annales de l'Institut Henri Poincar\'e, Probabilit\'es et Statistiques},
  volume  = {47},
  number  = {3},
  pages   = {725--747},
  year    = {2011},
  doi     = {10.1214/10-AIHP382}
}

\end{document}